\pdfoutput=1
\documentclass[11pt]{article}
\usepackage[margin=2.7cm]{geometry}
\usepackage{amsmath,amssymb,amsthm,mathtools}
\IfFileExists{dsfont.sty}{\usepackage{dsfont}}{}
\providecommand{\mathds}[1]{\mathbf{#1}}
\usepackage{enumitem}
\usepackage{booktabs}
\usepackage[hidelinks]{hyperref}
\usepackage{graphicx}
\graphicspath{{images/}}

\usepackage{placeins}
\theoremstyle{plain}
\newtheorem{theorem}{Theorem}[section]
\newtheorem{proposition}[theorem]{Proposition}
\newtheorem{lemma}[theorem]{Lemma}
\newtheorem{corollary}[theorem]{Corollary}
\theoremstyle{definition}
\newtheorem{definition}[theorem]{Definition}
\newtheorem{assumption}[theorem]{Assumption}
\newtheorem{remark}[theorem]{Remark}
\newtheorem{example}[theorem]{Example}

\newcommand{\Leb}{\mathrm{Leb}}
\newcommand{\one}{\mathds{1}}
\newcommand{\Bs}{\mathcal{B}_s}
\newcommand{\Bw}{\mathcal{B}_w}
\newcommand{\Vz}{V_0}
\newcommand{\UN}{U_N}
\newcommand{\UNz}{U_N^0}
\newcommand{\Rbar}{\overline{R}_N}

\title{High-accuracy certified computation of diffusion coefficients for deterministic and random dynamical systems}
\author{Jo\~ao L\'irio \and Isaia Nisoli\thanks{Instituto de Matem\'atica, Universidade Federal do Rio de
Janeiro, Av.\ Athos da Silveira Ramos 149, Centro de Tecnologia, Bloco C, Cidade Universit\'aria, Rio de
Janeiro, Brazil; Department of Mathematics, Hokkaido University, N10 W8, Kita-ku, Sapporo 001-0010,
Japan; RIES, Hokkaido University, N20 W10, Kita-ku, Sapporo 001-0020, Japan.} \and Stefano Galatolo\thanks{Dipartimento di Matematica, Universit\`a di Pisa, Largo
Pontecorvo 2, 56127 Pisa, Italy.}}
\date{}

\begin{document}
\maketitle

\begin{abstract}

We present a general method for computing certified enclosures of the
asymptotic variance $\sigma^2$ in the central limit theorem for Birkhoff
sums of deterministic and random dynamical systems on compact phase
spaces. Assuming a spectral gap for the transfer operator $L$, we
express $\sigma^2$ in terms of the zero-average solution $u$ of the
Poisson equation $(I-L)u=\hat\varphi h$, where $h$ is the invariant
density and $\hat\varphi=\varphi-\int\varphi h\,d\mathrm{Leb}$.
A finite-dimensional approximation of $u$ yields a variance estimate
with an explicit a posteriori error bound. We evaluate this bound
using the discretised operator, which also provides a bound on
$(I-L)^{-1}$ on the zero-integral subspace. The two-norm framework
uses Lasota--Yorke inequalities to accommodate finite regularity
and exploit analyticity when available.

We obtain certified enclosures with radii $4.0\times10^{-314}$ for
a perturbed doubling map and $7.63\times10^{-8}$ for a unimodal map
of finite regularity with additive Gaussian noise. For the logistic
map $x\mapsto 3.83x(1-x)$ with additive Gaussian noise modulo one,
the enclosures prove that the asymptotic variance of the observable
$\varphi(x)=\cos(2\pi x)$ depends non-monotonically on the noise
amplitude.
\end{abstract}

\section{Introduction}\label{sec:intro}

The central limit theorem describes the fluctuations of time averages
around their stationary mean. In the setting  considered here, its
statement can be summarised as follows. Let $(X_j)_{j\ge0}$ be the
stationary process generated by a deterministic or random dynamical
system on a compact phase space, with invariant density $h$, and let
$\varphi$ be a real observable. Under suitable regularity and spectral
gap assumptions, the Birkhoff sums satisfy
\[
\frac{S_n-n\mu}{\sqrt n}
\xrightarrow[n\to\infty]{\mathrm{d}}
\mathcal{N}(0,\sigma^2(\varphi)),
\qquad
S_n:=\sum_{j=0}^{n-1}\varphi(X_j),
\qquad
\mu:=\int\varphi h\,d\Leb.
\]
Thus, the asymptotic variance $\sigma^2(\varphi)$ determines the scale
of the limiting Gaussian fluctuations. A precise statement, including
the possibility $\sigma^2(\varphi)=0$, is given in
Theorem~\ref{thm:clt} in Section~\ref{sec:ng}.

\begin{figure}[ht]
\centering
\includegraphics[width=\textwidth]{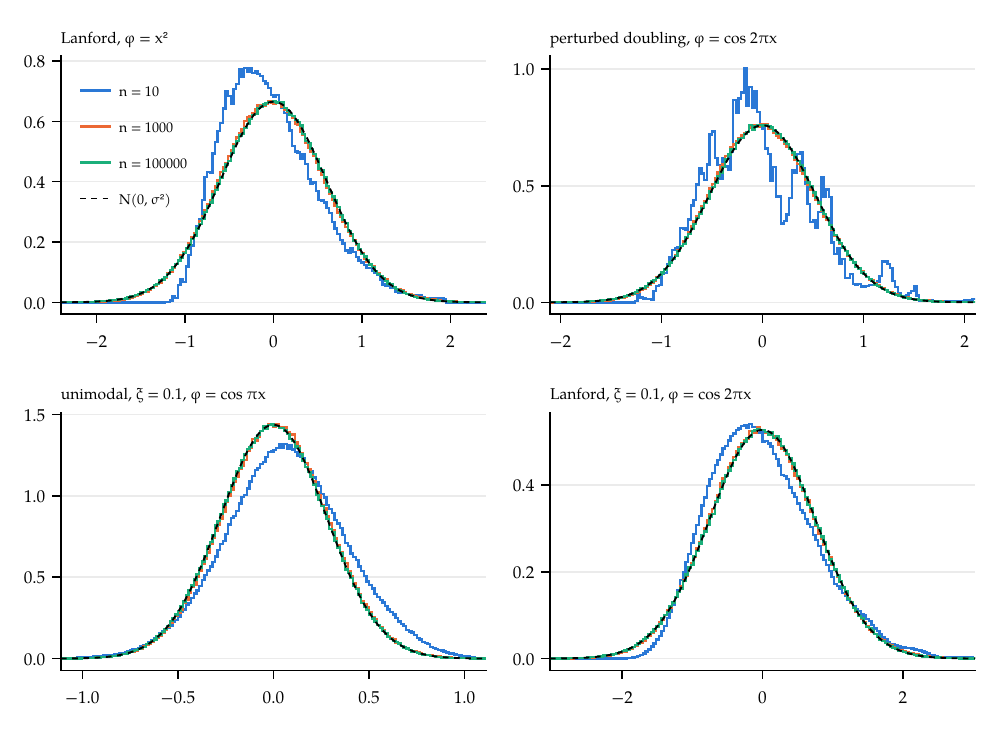}
\caption{Illustration of the central limit theorem.
Histograms of $(S_n-n\mu_N)/\sqrt n$ over $10^6$ orbits with
Lebesgue-distributed starting points, for $n=10$, $10^3$, and
$10^5$, are compared with Gaussian densities (dashed).
Here $\mu_N$ is the computed stationary mean, and the Gaussian
variances are the midpoints of the certified enclosures obtained
in Section~\ref{sec:examples}. Drawn by \texttt{docs/literate/figures.jl} of DiffusionExperiments.jl, \cite{DiffusionExperiments.jl},
from the record of \texttt{docs/literate/example9.jl}.}
\label{fig:histograms}
\end{figure}

Let $L$ denote the transfer operator of the deterministic map, or the
annealed transfer operator of the random map with independent,
identically distributed noise. Under the hypotheses of that theorem,
the asymptotic variance is given by the absolutely convergent
Green--Kubo formula
\[
\sigma^2(\varphi)
=
\int\hat\varphi^2h\,d\Leb
+
2\sum_{m\ge1}
\int\hat\varphi\,L^m(\hat\varphi h)\,d\Leb,
\qquad
\hat\varphi:=\varphi-\mu.
\]
The central limit theorem and this expression follow from the
spectral method of Nagaev~\cite{nagaev1957} and Guivarc'h and
Hardy~\cite{guivarch1988}; see~\cite{hennion2001} for the
functional analytic formulation used here. For completeness,
Section~\ref{sec:ng} gives a proof covering both the deterministic
and the annealed random setting.
The objective of the present work is indeed to compute this variance with
a rigorous bound on the error. More precisely, we seek a
\emph{certified enclosure} of $\sigma^2(\varphi)$: an interval with
floating-point representable endpoints that is proved to contain
the true value.
Figure~\ref{fig:histograms} illustrates the Gaussian limit through
empirical distributions of normalised Birkhoff sums for four of
the systems considered in Section~\ref{sec:examples}. The Gaussian
curves in the figure use the variance approximations certified in that section.

Certified values of the asymptotic variance can serve as benchmarks
for statistical inference in dynamical systems.
Refined distributional approximations, such as the Edgeworth
expansions studied by \cite{fernando2021edgeworth}, and bootstrap procedures
such as those developed in \cite{fernando2021bootstrap}, provide tools for quantifying
the uncertainty of estimates obtained from dynamical observations.
The asymptotic variance determines the Gaussian fluctuation scale
and enters the normalisation used in statistical procedures.
In the numerical experiments of~\cite{fernando2021bootstrap},
reference values of this variance are obtained by Monte Carlo
simulation. For systems to which our method applies, certified
enclosures can provide reliable benchmarks for assessing
variance estimates and the normalisation used in Gaussian
and bootstrap approximations.
This motivates the comparisons with empirical variance estimates
presented in the final section.

Our method is based on the Poisson equation
\[
(I-L)u=\hat\varphi h,
\qquad
\int u\,d\Leb=0.
\]
The spectral gap ensures that this equation has a unique solution
in the chosen space of regular functions with zero integral.
The Green--Kubo formula can then be rewritten as
\[
\sigma^2(\varphi)
=
2\langle u,\varphi\rangle
-
\int\hat\varphi^2h\,d\Leb.
\]
This reduces the computation of the variance to the approximation
of the invariant density $h$ and the Poisson solution $u$.
We compute approximations $h_N$ and $\tilde u$ in a
finite-dimensional space $\UN$, and use them to obtain an
approximation $\hat\sigma_N^2$ of the variance.
Theorem~\ref{thm:main} gives an explicit bound on
$|\sigma^2(\varphi)-\hat\sigma_N^2|$.

The certification follows the \emph{a posteriori} approach developed
by  \cite{galatolo2014elementary} for the rigorous
approximation of invariant measures. The guiding principle is to
combine information extracted from a finite-dimensional
approximation with analytic estimates controlling its discrepancy
from the original operator. In the present setting, this principle
is applied to both the invariant density and the Poisson equation.

More concretely, let $\UN$ be the finite-dimensional approximation
space, let $\Pi_N$ be the projection onto $\UN$, preserving
Lebesgue integrals, and let $Q_N:=\Pi_N L\Pi_N$ be the discretised
transfer operator. We compute an approximate invariant density
$h_N\in\UN$, normalised by $\int h_N\,d\Leb=1$, and set
\[
\varphi_N:=\Pi_N\varphi,
\qquad
\mu_N:=\int\varphi_Nh_N\,d\Leb,
\qquad
g_N:=\Pi_N(\varphi_Nh_N)-\mu_Nh_N.
\]
The function $g_N$ approximates
$\hat\varphi h$ and has zero integral by construction.
We then compute an approximate solution $\tilde u\in\UN$ of
\[
(I-Q_N)\tilde u=g_N,
\qquad
\int\tilde u\,d\Leb=0.
\]
The residuals
\[
Q_Nh_N-h_N
\qquad\text{and}\qquad
(I-Q_N)\tilde u-g_N
\]
measure how accurately $h_N$ and $\tilde u$ solve the discrete
equations. Their norms are bounded by verified finite-dimensional
computations, taking into account the errors in the numerical
representation of $Q_N$.

To turn residual bounds into bounds on the solution errors,
we need quantitative control of the inverse of $I-Q_N$ on the
zero-integral subspace of $\UN$. This is a finite-dimensional
problem: the required norm is bounded by verified matrix
computations. Projection estimates then control the discrepancy
between $L$ and $Q_N$, as well as the errors introduced when
approximating the observable and the source of the Poisson
equation. Together, these estimates account for both the numerical
solution of the discrete problems and the passage from the
discretised operator to the original one.
One further ingredient is a bound $R_s$ on the norm of
$(I-L)^{-1}$ on zero-integral functions in the strong space.
In the variance estimate, this bound is used to control the
regularity of the exact Poisson solution through
\[
\|u\|_s\le R_s\|\hat\varphi h\|_s.
\]
To obtain a certified upper bound for $R_s$, we combine
information computed from the finite-dimensional approximation
of $L$ with a Lasota--Yorke inequality for $L$ itself.
Appendix~\ref{app:bridge} details how these two ingredients enter
the weak-to-strong estimate of~\cite[Proposition~A.7]{nisoli2026}.
For spaces of analytic functions the
Lasota--Yorke inequality comes from the gain of domain of $L$ (Appendices~\ref{app:schemes} and~\ref{app:legendre}).
The resulting error estimate therefore combines quantities
computed from the discrete problem with explicit analytic bounds
associated with the system and the approximation scheme.

The rigorous computation of diffusion coefficients has been studied
through several complementary approaches. The work \cite{bahsoun2016} 
developed an algorithm based on
Ulam's discretisation for uniformly expanding maps, with explicit
error bounds and an application to Lanford's map.
For analytic expanding interval maps and analytic observables,
\cite{jenkinson2018} developed
a method based on periodic orbit data and dynamical determinants,
obtaining rapidly convergent approximations and certified bounds.
The work \cite{wormell2019} introduced spectral Galerkin methods
in Fourier and Chebyshev bases for uniformly expanding maps,
with quantitative approximation results for invariant densities
and resolvent data. These methods also yielded highly accurate
certified values of the diffusion coefficient for Lanford's map.

A closely related line of work concerns the stability of statistical
limit laws under perturbations of the transfer operator.
Building on the spectral stability framework of \cite{keller1999}, the work \cite{crimmins2019}
established stability of the asymptotic variance under deterministic,
stochastic, and numerical perturbations, with applications to
multidimensional piecewise expanding maps.
They subsequently developed Fourier approximation methods for
statistical quantities, including the asymptotic variance, for
Anosov maps on tori~\cite{crimmins2020}.
These works rigorously establish convergence of the numerical
approximations as the resolution increases, but do not provide
numerically evaluated, certified error bounds for the variance
at a fixed discretisation level.
The present work addresses this quantitative aspect by providing
explicit a posteriori bounds that can be evaluated using verified
computations to produce certified enclosures.

The certification developed here follows the a posteriori
approach of \cite{galatolo2014elementary},
which combines information extracted from a discretised operator
with analytic estimates to control the approximation error.
The framework of \cite{galatolo2023} provides general conditions on
transfer operators and finite-dimensional projections for
the rigorous approximation of invariant densities.
We adopt its functional analytic and discretisation framework
and extend the error analysis to the Poisson equation determining
the asymptotic variance. The resolvent perturbation estimates
of~\cite{nisoli2026} supply the additional bounds needed to
control the Poisson solution in the Lasota--Yorke setting.

Our contribution is a general, explicitly computable error bound
for the asymptotic variance, applicable to both deterministic
and annealed random dynamics. The bound combines the errors
in the invariant density, the observable, and the Poisson
solution, and can be evaluated by verified computations to
produce certified enclosures for individual systems and
observables. The framework accommodates different regularity
classes and discretisation schemes, as illustrated by
analytic spaces with Fourier and Legendre approximations.
In particular, smooth additive noise allows us to treat
non-expanding maps with critical points, including unimodal
and logistic maps. The examples demonstrate both the high
accuracy attainable in analytic settings and the use of
certified enclosures to establish qualitative properties,
such as a non-monotone dependence of the variance on the
noise intensity.

The paper is organised as follows.
Section~\ref{sec:setting} introduces the function spaces and the
assumptions on the transfer operator, the observable, and the
discretisation. Section~\ref{sec:ng} proves the central limit
theorem for deterministic and annealed random dynamics and expresses
the asymptotic variance through the solution of a Poisson equation.
Section~\ref{sec:error} bounds the errors in the invariant density
and the Poisson solution and combines them into the variance bound
of Theorem~\ref{thm:main}. Section~\ref{sec:examples} applies this
bound to deterministic expanding maps and to maps with additive
Gaussian noise. Section~\ref{sec:empirical} compares batch means
estimates from simulated orbits with the certified values and
examines the effect of floating-point precision for Lanford's map.

Appendix~\ref{app:analytic} derives the Lasota--Yorke and
discretisation estimates used for the Fourier scheme on a strip
and the Legendre scheme on a Bernstein ellipse. It also explains
how the entries of the discretised operators are rigorously
enclosed. Appendix~\ref{app:bridge} combines a Lasota--Yorke
inequality with estimates from the discretised operator to bound
$(I-L)^{-1}$ on the zero-integral subspace in the strong norm.

\section{The abstract setting}\label{sec:setting}

This section introduces the functional analytic framework used
throughout the paper. We specify the assumptions on the function
spaces, the transfer operator, and the observable, and then
describe the finite-dimensional discretisations used to
approximate the invariant density and the Poisson solution.
The framework builds on~\cite[Section~2]{galatolo2023}, for operators satisfying a
Lasota--Yorke inequality in a two-norm setting.

Let $X$ be $[0,1]$, $[-1,1]$ or the circle $\mathbb{T} = \mathbb{R}/\mathbb{Z}$, with normalised
Lebesgue measure $\Leb$; we write $\ell(f) := \int f\,d\Leb$ and $\langle f, g\rangle := \int f\bar g\,d\Leb$.

In this setting the weak norm is used to measure approximation errors and to
compute operator norms on finite-dimensional spaces. The strong
norm controls the regularity needed to estimate discretisation
errors and the Poisson solution. We choose the weak space to be
Hilbert so that the finite-dimensional operator norms can be
estimated through matrix singular values.

\begin{assumption}[spaces]\label{ass:spaces}
The weak space $(\Bw, (\cdot,\cdot)_w)$ is a Hilbert space of functions on $X$ containing the
constants, with norm $\|\cdot\|$, such that for $f, g \in \Bw$ and $\psi \in L^\infty$
\begin{equation}\label{eq:weak-norm}
|\ell(f)| \le \|f\|_{L^1} \le \|f\|,\qquad |\langle f, g\rangle| \le \|f\|\,\|g\|,\qquad
\|\psi f\| \le \|\psi\|_\infty\|f\| .
\end{equation}
$\Bs \subset \Bw$ is a space of more regular functions containing the constants, with a norm
$\|\cdot\|_s$ for which it is a Banach space compactly embedded in $\Bw$, and $E_{s\to w}$ is such that
$\|f\| \le E_{s\to w}\|f\|_s$. The norm is $\|f\|_s = \|f\|_{L^1} + V(f)$, where $V$ is a seminorm on $\Bs$
and there are $S_1, S_2 \ge 0$ such that
\begin{enumerate}[label=(\alph*), nosep]
\item $V(\one) = 0$;
\item $\|f\| \le S_1V(f) + S_2\|f\|_{L^1}$ for $f \in \Bs$;
\end{enumerate}
then $E_{s\to w} = \max\{S_1, S_2\}$.
\end{assumption}

The Hilbert structure is what makes the discrete quantities computable: if $(e_j)$ is a basis of a
finite-dimensional subspace of $\Bw$ and $G_{ij} := (e_j, e_i)_w$ its Gram matrix, the norm of an
operator on that subspace is the spectral norm of its matrix conjugated by a Cholesky factor of $G$
(Section~\ref{sec:error}). The weak space used below is $L^2 := L^2(X, \Leb)$, with
$(f, g)_w = \langle f, g\rangle$; since $\Leb$ is a probability, \eqref{eq:weak-norm} holds there by
$|\ell(f)| \le \|f\|_{L^1} \le \|f\|_{L^2}$, the Cauchy--Schwarz inequality, and
$\|\psi f\|_{L^2} \le \|\psi\|_\infty\|f\|_{L^2}$.

\begin{example}\label{ex:spaces} 
The spaces used in Section~\ref{sec:examples}, with $\Bw = L^2(X, \Leb)$:
\begin{itemize}[nosep]
\item the space $\Bs = \mathcal{A}_\eta$ of analytic functions on a strip, with
  $V(f) = \sum_{j\ne0}e^{2\pi\eta|j|}|\hat f_j|$; two norms, $S_1 = S_2 = 1$
  (Definition~\ref{def:A-eta});
\item the space $\Bs = E_{\rho,2}$ of analytic functions on a Bernstein ellipse, on $[-1,1]$, with
  $V(f) = \|f - \ell(f)\one\|_\rho$; two norms, $S_1 = (1 - \rho^{-2})^{-1/2}$, $S_2 = 1$
  (Lemma~\ref{lem:legendre-two-norms}).
\end{itemize}
\end{example}

\begin{assumption}[operator]\label{ass:operator}
The operator $L : \Bs \to \Bs$ is bounded and positive, $\ell(Lf) = \ell(f)$ and
$\|Lf\|_{L^1} \le \|f\|_{L^1}$. Moreover:
\begin{itemize}[leftmargin=3.2em]
\item[\textbf{(H1)}] one of the following holds:
  \begin{enumerate}[label=(\roman*), nosep]
  \item $V(Lf) \le AV(f) + B\|f\|_{L^1}$ for $f \in \Bs$, with $0 < A < 1$ and $B \ge 0$;
  \item the same with $A = 0$: $V(Lf) \le B\|f\|_{L^1}$.
  \end{enumerate}
\end{itemize}
We say that $L$ satisfies a one step Lasota--Yorke inequality, and we assume moreover that $L$
extends to a bounded operator on $\Bw$, with $M_w := \|L\|_{\Bw\to\Bw}$.
\end{assumption}

\begin{example}[deterministic]\label{ex:deterministic}
Let $T : X \to X$ be nonsingular and $L$ its transfer operator, $\int (Lf)\,g\,d\Leb = \int f\,(g\circ T)\,d\Leb$.
\end{example}

\begin{example}[annealed random]\label{ex:annealed}
Let $X_{n+1} = F_{\omega_n}(X_n)$, with $(\omega_n)$ independent and identically distributed and
independent of $X_0$, each $F_\omega$ nonsingular; $L f := \mathbb{E}_\omega[L_{F_\omega}f]$ is the
density of $X_1$ when $X_0$ has density $f$. For additive noise,
$X_{n+1} = T(X_n) + \omega_n$ on $\mathbb{T}$ with $\omega_n$ of density $\rho_\xi$,
$L = N_\xi \circ L_T$ with $N_\xi f := \rho_\xi * f$; see~\cite{galatolo2025} for this setting.
Case~(ii) of~(H1) holds when $V(\rho_\xi * g) \le V(\rho_\xi)\|g\|_{L^1}$, with $B = V(\rho_\xi)$
(Appendix~\ref{app:schemes}); it uses no expansion of $T$.
\end{example}

\begin{remark}\label{rem:LY}
Under~(H1),
\[
\|Lf\|_s \le AV(f) + (1 + B)\|f\|_{L^1},\qquad
\|L\|_{\Bs\to\Bs} \le \max\{A, 1 + B\},
\]
since $\|Lf\|_{L^1} \le \|f\|_{L^1}$.
Iterating the Lasota--Yorke inequality and using the
$L^1$-contraction property gives, for $n\ge1$,
\[
V(L^n f)
\le A^n V(f)
   +B\sum_{j=0}^{n-1}A^{n-1-j}\|L^j f\|_{L^1}
\le A^n V(f)+\frac{B}{1-A}\|f\|_{L^1}.
\]
Adding $\|L^nf\|_{L^1} \le \|f\|_{L^1}$,
\[
\|L^n f\|_s
\le A^n V(f)
+\left(1 + \frac{B}{1-A}\right)\|f\|_{L^1}.
\]
Since $B_s$ is compactly embedded in $B_w$ and $B_w$
is continuously embedded in $L^1$, the inclusion
$B_s\hookrightarrow L^1$ is compact. The standard
essential spectral radius estimate therefore yields
$r_{\mathrm{ess}}(L|_{B_s})\le A$; see~\cite{hennion2001}.
\end{remark}

\begin{assumption}[spectral gap and observable]\label{ass:gap}
\leavevmode
\begin{itemize}[leftmargin=3.2em]
\item[\textbf{(H2)}] The operator $L$ has $1$ as a simple eigenvalue on $\Bs$, with eigenvector $h$,
  $\ell(h) = 1$, and the rest of the spectrum of $L$ on $\Bs$ is contained in a disc of radius
  $\theta < 1$.
\item[\textbf{(H3)}] The observable $\varphi \in L^\infty$ is real, and multiplication by $\varphi$,
  $M_\varphi f := \varphi f$, is bounded on $\Bs$.
\end{itemize}
\end{assumption}

Assumption (H2) ensures that the Poisson equation has a unique
solution with zero integral and provides the spectral hypothesis
for the central limit theorem. In the examples, it is verified
from the dynamics. The numerical estimates developed below
provide quantitative bounds on the resolvent needed for
certification.

Under~(H2), $\ell$ vanishes on the spectral subspace complementary to $h$, since $\ell\circ L = \ell$
and $L^n \to 0$ there; so $L^nf \to \ell(f)h$ in $\Bs$. Applied to $f = \one$, with
$L^n\one \ge 0$, this gives $h \ge 0$ and $\|h\|_{L^1} = 1$.

\begin{lemma}\label{lem:h-bound}
Under~(H1), if $Lu = u$ then $V(u) \le B\|u\|_{L^1}/(1 - A)$ and
$\|u\|_s \le \bigl(1 + B/(1 - A)\bigr)\|u\|_{L^1}$. In particular
$\|h\|_s \le 1 + B/(1 - A)$.
\end{lemma}

\begin{proof}
We have $V(u) = V(Lu) \le AV(u) + B\|u\|_{L^1}$, and $\|u\|_s = \|u\|_{L^1} + V(u)$.
\end{proof}

\begin{definition}[compatible discretisation]\label{def:discretisation}
A bounded finite-rank projection $\Pi_N:B_w\to B_w$, with
range $\UN\subset B_s$, which maps real-valued functions
to real-valued functions, is a compatible discretisation
if there exist constants $K_N\ge0$ and $P_w>0$ such that
the following properties hold.
\begin{itemize}[leftmargin=3.2em]
\item[\textbf{(P0)}] $\ell(\Pi_N f) = \ell(f)$;
\item[\textbf{(P1)}] $\|f - \Pi_N f\| \le K_NV(f)$ for $f \in \Bs$;
\item[\textbf{(P2)}] $\|\Pi_N f\| \le P_w\|f\|$ for $f \in \Bw$.
\end{itemize}
The range $\UN$ is the approximating space.
\end{definition}

\begin{definition}[discretised operator]\label{def:QN}
The discretised operator is $Q_N := \Pi_N L \Pi_N$. By~(P0), $\ell(Q_N f) = \ell(f)$. We write
\[
\Vz := \{f \in \Bw : \ell(f) = 0\},\qquad \UNz := \UN \cap \Vz,\qquad
\delta_N := \|L - Q_N\|_{\Bs \to \Bw}.
\]
\end{definition}

The discretised operator $Q_N$ preserves integrals, but is not
required to be positive. Whenever its resolvent on the
zero-integral subspace is used, invertibility is verified
by the finite-dimensional bounds described in Section~\ref{sec:error}.

\begin{lemma}\label{lem:deltaN}
The constant $\delta_N$ satisfies $\delta_N \le K_N\bigl(\|L\|_{\Bs\to\Bs} + P_wM_w\bigr)$.
\end{lemma}

\begin{proof}
Write $L - Q_N = (I - \Pi_N)L + \Pi_N L(I - \Pi_N)$ and apply~(P1) to $Lf$ in the first term and to $f$ in
the second; $V \le \|\cdot\|_s$.
\end{proof}

\begin{remark}
When $\Pi_N$ is the orthogonal projection onto a space containing $\one$, (P0)
holds and $P_w = 1$. No bound of $\Pi_N$ in $\Bs$ is used.
\end{remark}

\section{The central limit theorem}\label{sec:ng}

This section recalls the spectral proof of the central limit
theorem in a form covering both deterministic dynamics and
the annealed random setting. The main purpose is to identify
the asymptotic variance and express it through the solution
of a Poisson equation. This representation will be the starting
point for the certified approximation developed in
Section~\ref{sec:error}.

Under~(H2), $\mathcal{P} f := \ell(f)h$ is the spectral projection of $L$ at $1$, and $\Vz \cap \Bs$ is
invariant under $L$ with $\|L^n|_{\Vz\cap\Bs}\|_s \le C\theta_1^n$ for some $C$ and
$\theta_1 \in (\theta, 1)$. We write
\[
\mu := \int\varphi h\,d\Leb,\qquad \hat\varphi := \varphi - \mu,\qquad
u := (I - L)^{-1}(\hat\varphi h) \in \Vz \cap \Bs .
\]

Since $\ell(\hat\varphi h)=0$ and $\hat\varphi h\in\Bs$
by~(H3), $u$ is well defined and is the unique solution in
$\Vz\cap\Bs$ of the Poisson equation
\[
(I-L)u=\hat\varphi h.
\]

In both examples of Section~\ref{sec:setting} the process $(X_n)$ is stationary when $X_0$ has
density $h$; $S_n := \sum_{j=0}^{n-1}\varphi(X_j)$, with $X_j = T^jX_0$ in the deterministic case.
The twisted operators are $L_t f := L(e^{it\varphi}f)$, $t \in \mathbb{R}$.

\begin{lemma}\label{lem:char}
For $n \ge 1$, $\mathbb{E}[e^{itS_n}] = \ell(L_t^n h)$.
\end{lemma}

\begin{proof}
Let $\mu_n(A) := \mathbb{E}[e^{itS_n}\one_A(X_n)]$. In the annealed case, $\omega_n$ is independent
of $(X_0,\dots,X_n)$, so if $\mu_n$ has density $f_n$ then $\mu_{n+1}$ has density
$L(e^{it\varphi}f_n) = L_tf_n$; $f_0 = h$. The deterministic case is the case of a single map. Then
$\mathbb{E}[e^{itS_n}] = \mu_n(X) = \ell(L_t^nh)$.
\end{proof}

\begin{proposition}\label{prop:spectral-data}
Assume~(H2) and~(H3). There are $t_0 > 0$, $C' > 0$, $\theta' < 1$ and analytic maps
$t \mapsto \lambda(t)$, $t \mapsto \mathcal{P}_t$ on $(-t_0, t_0)$ with
$L_t = \lambda(t)\mathcal{P}_t + N_t$, $\mathcal{P}_t$ a rank-one projection, $\mathcal{P}_tN_t = N_t\mathcal{P}_t = 0$,
$\|N_t^n\|_s \le C'\theta'^n$, $\lambda(0) = 1$, $\mathcal{P}_0 = \mathcal{P}$. If $\mu = 0$ then
$\lambda'(0) = 0$ and
\begin{equation}\label{eq:sigma2}
-\lambda''(0) = \sigma^2(\varphi) := \int\varphi^2h\,d\Leb + 2\sum_{m\ge1}\int\varphi\,L^m(\varphi h)\,d\Leb
= 2\langle u, \varphi\rangle - \int\varphi^2h\,d\Leb,
\end{equation}
the series converging absolutely.
\end{proposition}

\begin{proof}
By~(H3), $L_t = L\exp(itM_\varphi)$ is an analytic family in $\mathcal{L}(\Bs)$ with $L_0 = L$. Since
$1$ is a simple isolated eigenvalue of $L$, analytic perturbation theory~\cite{kato1995}
gives $\lambda$, $\mathcal{P}_t$ and $N_t$ as stated: $\mathcal{P}_t$ is the Riesz projection of $L_t$ on a small
circle around $1$, and $\|N_t^n\|_s \le C'\theta'^n$ holds uniformly for $|t| < t_0$ because the
spectrum of $L_t$ outside that circle stays in a disc of radius $\theta' < 1$.

Let $r_t := \mathcal{P}_th/\ell(\mathcal{P}_th)$, so $L_tr_t = \lambda(t)r_t$, $\ell(r_t) = 1$, $r_0 = h$, hence
$\ell(r'_0) = \ell(r''_0) = 0$. Expand $L_t = L + itLM_\varphi - \tfrac{t^2}{2}LM_\varphi^2 + O(t^3)$
in $\mathcal{L}(\Bs)$ and compare coefficients in $L_tr_t = \lambda(t)r_t$. At order $1$:
$iL(\varphi h) + Lr'_0 = \lambda'(0)h + r'_0$. Applying $\ell$, and $\ell\circ L = \ell$, gives
$\lambda'(0) = i\mu = 0$, and then $r'_0 = i(I - L)^{-1}L(\varphi h) = i\sum_{m\ge1}L^m(\varphi h)$,
since $\varphi h \in \Vz\cap\Bs$. At order $2$:
$-L(\varphi^2h) + 2iL(\varphi r'_0) + Lr''_0 = \lambda''(0)h + r''_0$; applying $\ell$,
\[
\lambda''(0) = -\int\varphi^2h\,d\Leb + 2i\int\varphi r'_0\,d\Leb
= -\int\varphi^2h\,d\Leb - 2\sum_{m\ge1}\int\varphi L^m(\varphi h)\,d\Leb.
\]
The terms of the series are bounded by $\|\varphi\|_\infty E_{s\to w}C\theta_1^m\|\varphi h\|_s$. Finally
$u = \sum_{m\ge0}L^m(\varphi h)$ gives the second expression in~\eqref{eq:sigma2}.
\end{proof}

For $\mu \ne 0$ the twisted operators of $\hat\varphi$ are $e^{-it\mu}L_t$, with the same projections,
and we set $\sigma^2(\varphi) := \sigma^2(\hat\varphi)$. Since $\ell(u) = 0$,
$\langle u, \hat\varphi\rangle = \langle u, \varphi\rangle$, and $\int\hat\varphi^2h = \int\varphi^2h - \mu^2$, so
\begin{equation}\label{eq:sigma2-noncentred}
\sigma^2(\varphi) = 2\langle u, \varphi\rangle - \int\varphi^2h\,d\Leb + \mu^2 .
\end{equation}

The quantity $\sigma^2(\varphi)$  coincides
with the asymptotic growth rate of the variance of the
stationary Birkhoff sums. Indeed, writing
\[
C(k):=\int\hat\varphi\,L^k(\hat\varphi h)\,d\Leb,
\qquad k\ge0,
\]
stationarity gives
\[
\frac{1}{n}\operatorname{Var}_h(S_n)
=
C(0)+2\sum_{k=1}^{n-1}
\left(1-\frac{k}{n}\right)C(k).
\]
Since $\sum_{k\ge1}|C(k)|<\infty$, it follows that
\[
\sigma^2(\varphi)
=
\lim_{n\to\infty}\frac{1}{n}\operatorname{Var}_h(S_n)
\ge0.
\]
Here $\operatorname{Var}_h$ denotes variance for the stationary
process with initial density $h$.

\begin{theorem}\label{thm:clt}
Assume~(H2) and~(H3) and let $X_0$ have density $h$. Then
$(S_n - n\mu)/\sqrt n \to \mathcal{N}(0, \sigma^2(\varphi))$ in distribution.
\end{theorem}

When $\sigma^2(\varphi)=0$, the limiting law is the point
mass at zero.

\begin{proof}
Replace $\varphi$ by $\hat\varphi$. Fix $t$ and let $s_n := t/\sqrt n$. By Lemma~\ref{lem:char} and
Proposition~\ref{prop:spectral-data}, for $n$ large,
$\mathbb{E}[e^{itS_n/\sqrt n}] = \lambda(s_n)^n\ell(\mathcal{P}_{s_n}h) + \ell(N_{s_n}^nh)$. Here
$|\ell(N_{s_n}^nh)| \le E_{s\to w}C'\theta'^n\|h\|_s \to 0$, $\ell(\mathcal{P}_{s_n}h) \to \ell(h) = 1$, and
$\lambda(s) = 1 - \tfrac{\sigma^2}{2}s^2 + o(s^2)$ gives
$\lambda(s_n)^n \to e^{-\sigma^2t^2/2}$. Conclude by L\'evy's continuity theorem.
\end{proof}

The proof is that of Nagaev~\cite{nagaev1957}, in the form of Guivarc'h and
Hardy~\cite{guivarch1988} for quasi-compact operators on a space of regular functions;
see~\cite{hennion2001} for the general quasi-compact setting.

\section{The error bound}\label{sec:error}

This section derives a certified error bound for the asymptotic
variance from finite-dimensional approximations of the invariant
density and the Poisson solution. We first obtain a resolvent
bound for the discretised operator on zero-integral functions.
We then estimate the error in the invariant density and propagate
it through the centred Poisson equation to the variance formula.
The resulting bound separates the contributions of discretisation,
numerical residuals, and approximation of the observable.

We assume that $I-Q_N$ is invertible on $\UN^0$.
This condition, together with a bound on the norm of its inverse,
is verified by finite-dimensional computations.

Throughout, (H2), (H3), (P0)--(P2) hold and norms without subscript are $\Bw$ norms.
\[
R_N := \bigl\|(I - Q_N|_{\UNz})^{-1}\bigr\|_{\Bw\to\Bw},\qquad
R_s := \bigl\|(I - L)^{-1}|_{\Vz\cap\Bs}\bigr\|_{\Bs\to\Bs}.
\]
The constant $R_N$ is the norm of the inverse of a finite matrix: if $(e_j)$ is a basis of $\UNz$ with Gram
matrix $G = C^*C$ and $A$ represents $Q_N|_{\UNz}$, then $R_N = \|C(I - A)^{-1}C^{-1}\|_2$. The constant $R_s$ is
bounded in Appendix~\ref{app:bridge}.

In the Fourier and Legendre schemes the basis is orthonormal, so $C = I$ and
$R_N = \|(I - A)^{-1}\|_2$, and $A$ is known through an interval matrix $\mathbf A$ enclosing it entry by
entry.

\begin{lemma}\label{lem:RN}
Let $M_0$ be a matrix of floating-point numbers, $m \ge \|M_0^{-1}\|_2$, and
\[
\Delta \ge \Bigl(\sum_{i,j}\sup_{x\in(I - \mathbf A)_{ij}}|x - (M_0)_{ij}|^2\Bigr)^{1/2}.
\]
If $m\Delta < 1$, then $I - A$ is
invertible and $R_N \le m/(1 - m\Delta)$.
\end{lemma}

\begin{proof}
We have $\|I - A - M_0\|_2 \le \|I - A - M_0\|_F \le \Delta$, and
$I - A = M_0\bigl(I + M_0^{-1}(I - A - M_0)\bigr)$ with $\|M_0^{-1}(I - A - M_0)\|_2 \le m\Delta < 1$; the second
factor is inverted by a Neumann series, with norm of the inverse at most $1/(1 - m\Delta)$.
\end{proof}

We take for $M_0$ the floating-point midpoint of $I - \mathbf A$, and for $m$ the reciprocal, rounded up, of
a verified lower bound on the smallest singular value of $M_0$~\cite{rump2011}, computed by
\texttt{svd\_bound\_L2\_opnorm\_inverse} of BallArithmetic.jl, \cite{BallArithmetic.jl}, in double precision; $\Delta$ is evaluated in
interval arithmetic at the working precision.

\subsection{The discrete resolvent on mean-zero functions}

The operator $Q_N$ is defined on all of $\Bw$, and the Poisson error below has components outside $\UN$.

\begin{lemma}\label{lem:resolvent-V0}
The operator $I - Q_N$ is invertible on $\Vz$ if and only if $I - Q_N|_{\UNz}$ is, and for $g \in \Vz$
\[
\|(I - Q_N)^{-1}g\| \le R_N\|\Pi_Ng\| + \|(I - \Pi_N)g\| \le \Rbar\|g\|,\qquad
\Rbar := R_NP_w + \|I - \Pi_N\|.
\]
If $\Pi_N$ is orthogonal in $\Bw$, $\|(I - Q_N)^{-1}|_{\Vz}\| \le \max\{1, R_N\}$.
\end{lemma}

\begin{proof}
For $f \in \Vz$, $(I - Q_N)f = g$ splits, applying $\Pi_N$ and $I - \Pi_N$, into
$(I - Q_N)\Pi_Nf = \Pi_Ng$ and $(I - \Pi_N)f = (I - \Pi_N)g$, since $\Pi_NQ_N = Q_N = Q_N\Pi_N$.
By~(P0), $\Pi_Nf, \Pi_Ng \in \UNz$. So $f = (I - Q_N|_{\UNz})^{-1}\Pi_Ng + (I - \Pi_N)g$. In the
orthogonal case $\|f\|^2 = \|\Pi_Nf\|^2 + \|(I - \Pi_N)f\|^2 \le \max\{1, R_N\}^2\|g\|^2$.
\end{proof}

We write $\Rbar$ also for $\max\{1, R_N\}$ in the orthogonal case.

\subsection{The invariant density}

Let $h_N \in U_N \cap L^\infty$ with $\ell(h_N) = 1$ be a computed approximate
fixed point of $Q_N$, and $\varepsilon_N := \|Q_N h_N - h_N\|$. Boundedness of
$h_N$ makes every term of $\hat\sigma_N^2$ well defined: by~\eqref{eq:weak-norm},
$\varphi_N h_N \in \mathcal{B}_w$ and $\int \varphi_N^2 h_N \, d\mathrm{Leb}
= \langle \varphi_N h_N, \varphi_N \rangle$. In the Fourier and Legendre schemes
$U_N$ consists of trigonometric polynomials and polynomials, so
$U_N \subset L^\infty$ and $\|h_N\|_\infty$ is bounded from the coefficients
of $h_N$.

\begin{lemma}\label{lem:density}
The distance $d_N := \|h - h_N\|$ satisfies $d_N \le \Rbar\,(\delta_N\|h\|_s + \varepsilon_N)$.
\end{lemma}

\begin{proof}
Let $v := h - h_N \in \Vz$; then $(I - Q_N)v = (L - Q_N)h + (Q_Nh_N - h_N)$, using $Lh = h$; both terms
are in $\Vz$. Apply Lemma~\ref{lem:resolvent-V0}.
\end{proof}

This is~\cite[Theorem~3.4]{galatolo2023}, with $\sum_kC_k$ there replaced by $\Rbar$.

\subsection{The variance}

Let $\varphi_N := \Pi_N\varphi$ and
\[
\mu_N := \int\varphi_Nh_N\,d\Leb,
\qquad
g_N := \Pi_N(\varphi_Nh_N) - \mu_Nh_N \in \UNz .
\]
Let $\tilde u \in \UNz$ be a computed approximate solution of
$(I-Q_N)\tilde u=g_N$, with residual
$\tilde r := (I-Q_N)\tilde u-g_N$, and
\begin{equation}\label{eq:sigma2-hat}
\hat\sigma^2_N
:=
2\langle\tilde u,\varphi_N\rangle
-\int\varphi_N^2h_N\,d\Leb+\mu_N^2 .
\end{equation}
Every term of $\hat\sigma^2_N$, $\tilde r$ and $\varepsilon_N$
is a finite computation in $\UN$ or, for products, in a space
containing $\UN\cdot\UN$.

\begin{theorem}\label{thm:main}
Let $k_N \ge \|\varphi-\varphi_N\|$, let $d_N$ be as in
Lemma~\ref{lem:density}, and define
\begin{align*}
c_N
&:= \|\varphi\|d_N+\|h_N\|k_N,\\
\Delta_N
&:= K_N\|\varphi h\|_s
+P_w\bigl(\|\varphi\|_\infty d_N+\|h_N\|_\infty k_N\bigr)
+c_N\bigl(\|h_N\|+d_N\bigr)+|\mu_N|d_N .
\end{align*}
The quantities $c_N$ and $\Delta_N$ control, respectively,
the error in the stationary mean and the error in the centred
source of the Poisson equation:
\[
|\mu-\mu_N|\le c_N,
\qquad
\|\hat\varphi h-g_N\|\le\Delta_N.
\]
The resulting error bound for the asymptotic variance is
\[
|\sigma^2(\varphi)-\hat\sigma^2_N|
\le E_{\mathrm{P}}+E_{\mathrm{III}}+E_2+E_\mu,
\]
where
\begin{align*}
E_{\mathrm{P}}
&:= 2\|\varphi\|\,\Rbar\,
\bigl(\delta_NR_s\|\hat\varphi h\|_s
+\Delta_N+\|\tilde r\|\bigr),\\
E_{\mathrm{III}}
&:= 2\,|\langle\tilde u,\varphi-\varphi_N\rangle|,\\
E_2
&:= \|\varphi\|_\infty\|\varphi\|\,d_N
+\|h_N\|_\infty k_N\bigl(\|\varphi\|+\|\varphi_N\|\bigr),\\
E_\mu
&:= c_N\bigl(2|\mu_N|+c_N\bigr).
\end{align*}
The four contributions correspond, respectively, to the error
in the Poisson solution, the approximation of the observable
in the pairing with $\tilde u$, the error in the second-moment
term, and the error in the squared stationary mean.

Moreover, $E_{\mathrm{III}}\le 2\|\tilde u\|k_N$, and
$E_{\mathrm{III}}=0$ if $\Pi_N$ is orthogonal for
$\langle\cdot,\cdot\rangle$, as in the Fourier case.
\end{theorem}

\begin{proof}
By~\eqref{eq:sigma2-noncentred} and~\eqref{eq:sigma2-hat},
\[
\begin{split}
\sigma^2-\hat\sigma^2_N
={}&2\langle u-\tilde u,\varphi\rangle
+2\langle\tilde u,\varphi-\varphi_N\rangle\\
&-\Bigl(\int\varphi^2h-\int\varphi_N^2h_N\Bigr)
+(\mu^2-\mu_N^2).
\end{split}
\]

\emph{First term.}
Let $e:=u-\tilde u\in\Vz$. Since
$(I-L)u=\hat\varphi h$, we have
\[
(I-Q_N)e
=
(L-Q_N)u+(\hat\varphi h-g_N)-\tilde r.
\]
The three terms on the right-hand side represent the operator
discretisation error, the error in the centred source, and the
residual of the computed Poisson solution. Each has zero integral.
Lemma~\ref{lem:resolvent-V0} therefore gives
\[
\|e\|
\le
\Rbar\left(
\delta_N\|u\|_s
+\|\hat\varphi h-g_N\|
+\|\tilde r\|
\right).
\]
The exact Poisson solution satisfies
\[
\|u\|_s\le R_s\|\hat\varphi h\|_s.
\]
It remains to estimate the error in the centred source.

First, the identity
\[
\varphi h-\varphi_Nh_N
=
\varphi(h-h_N)+(\varphi-\varphi_N)h_N
\]
and the pairing bound of Section~\ref{sec:setting} imply
\[
|\mu-\mu_N|
\le
\|\varphi\|d_N+\|h_N\|k_N
=
c_N.
\]
For the source, we use the decomposition
\[
\hat\varphi h-g_N
=
(I-\Pi_N)(\varphi h)
+\Pi_N(\varphi h-\varphi_Nh_N)
-(\mu h-\mu_Nh_N).
\]
The projection error is bounded by
\[
\|(I-\Pi_N)(\varphi h)\|
\le K_N\|\varphi h\|_s,
\]
while
\[
\|\Pi_N(\varphi h-\varphi_Nh_N)\|
\le
P_w\bigl(
\|\varphi\|_\infty d_N+\|h_N\|_\infty k_N
\bigr).
\]
Finally, writing
$\mu h-\mu_Nh_N=(\mu-\mu_N)h+\mu_N(h-h_N)$,
we obtain
\[
\|\mu h-\mu_Nh_N\|
\le
c_N\|h\|+|\mu_N|d_N
\le
c_N(\|h_N\|+d_N)+|\mu_N|d_N.
\]
Combining these estimates gives
$\|\hat\varphi h-g_N\|\le\Delta_N$, and hence
\[
\|u-\tilde u\|
\le
\Rbar\left(
\delta_NR_s\|\hat\varphi h\|_s
+\Delta_N+\|\tilde r\|
\right).
\]
Applying the pairing bound once more yields
\[
2|\langle u-\tilde u,\varphi\rangle|
\le E_{\mathrm{P}}.
\]

\emph{Second term.}
Its absolute value is $E_{\mathrm{III}}$; if $\Pi_N$ is
orthogonal for $\langle\cdot,\cdot\rangle$, then
$\tilde u\in\UN$ and $\varphi-\varphi_N\perp\UN$.

\emph{Third term.}
We write
\[
\varphi^2h-\varphi_N^2h_N
=
\varphi^2(h-h_N)
+(\varphi-\varphi_N)(\varphi+\varphi_N)h_N.
\]

\emph{Fourth term.}
We have
\[
|\mu^2-\mu_N^2|
=
|\mu-\mu_N|\,|\mu+\mu_N|
\le c_N(2|\mu_N|+c_N).
\]
\end{proof}

\begin{remark}\label{rem:inputs}
To apply Theorem~\ref{thm:main}, all quantities on the
right-hand side must be replaced by certified upper bounds.
In particular, the terms involving the exact invariant
density $h$ do not require knowledge of $h$ itself.

In particular, $d_N$ may be replaced throughout
Theorem~\ref{thm:main} by the computable upper bound from
Lemma~\ref{lem:density}, since the error bound is nondecreasing
in $d_N$.

The finite-dimensional computations provide bounds for
$R_N$, the residuals $\|\tilde r\|$ and $\varepsilon_N$,
and the norms of $h_N$, $\varphi_N$, and $\tilde u$,
together with an enclosure of $\mu_N$.
The discretisation estimates provide $K_N$, $P_w$, and
$\delta_N$; see Lemma~\ref{lem:deltaN},
Appendix~\ref{app:analytic}, and the direct bounds of
Proposition~\ref{prop:analytic}.
If $\varphi\in\Bs$, one may take
$k_N=K_N\|\varphi\|_s$, or use a sharper bound when available.

The remaining inputs are a bound on $\|h\|_s$
(see Lemma~\ref{lem:h-bound}), a bound on the multiplication
operator $M_\varphi$ on $\Bs$, and the strong resolvent
bound $R_s$.
The source norms appearing in the theorem are then controlled by
\[
\|\varphi h\|_s
\le \|M_\varphi\|_s\|h\|_s,
\qquad
\|\hat\varphi h\|_s
\le
\bigl(\|M_\varphi\|_s+\|\varphi\|_\infty\bigr)\|h\|_s.
\]
Thus neither the exact density $h$ nor the exact Poisson
solution $u$ needs to be computed.
The constant $R_s$ is used only to bound
$\|u\|_s\le R_s\|\hat\varphi h\|_s$, and this bound enters
the error estimate multiplied by $\delta_N$.
\end{remark}

\begin{remark}
To obtain a certified enclosure, the numerical evaluation of
the discrete variance formula must also be rigorous.
Suppose that verified evaluation of~\eqref{eq:sigma2-hat} gives
\[
\hat\sigma_N^2\in[a_N,b_N],
\]
and let $E_N$ be a certified upper bound for
$E_{\mathrm{P}}+E_{\mathrm{III}}+E_2+E_\mu$.
Then
\[
\sigma^2(\varphi)\in[a_N-E_N,b_N+E_N],
\]
where the lower and upper endpoints are evaluated with outward
rounding. Since $\sigma^2(\varphi)\ge0$, this enclosure may
also be intersected with $[0,\infty)$.
\end{remark}

\begin{remark}
The error in the stationary mean is accounted for through
$c_N$, both in the source bound $\Delta_N$ and in $E_\mu$.
The discrete source $g_N$ has exactly zero integral, and
the resolvent of $L$ is applied only to the exactly centred
source $\hat\varphi h$. The same resolvent problem arises in the rigorous computation of linear response \cite{nisoli2023}.
\end{remark}
\section{Examples}\label{sec:examples}

Each example instantiates one case of~(H1): Lanford's map in the Legendre scheme on $E_{\rho,2}$,
case~(i); a perturbation of the doubling map in the Fourier scheme on $\mathcal{A}_\rho$, case~(i); a unimodal map and Lanford's map with additive Gaussian noise in the Fourier scheme on
$\mathcal{A}_\eta$, case~(ii); the logistic map with Gaussian noise, as a function of the noise,
in the setting of the unimodal map. In the two deterministic examples (H2) is classical: a $C^2$
expanding map with full branches is exact~\cite{lasota1994}, so $L^nf \to \ell(f)h$ in $L^1$, which
excludes eigenvalues of modulus $1$ other than a simple $1$ for any space $\Bs \subset L^1$ on
which $\ell$ is continuous and the essential spectral radius of $L$ is less than $1$, here by
Remark~\ref{rem:LY}. In the noisy examples it follows from a Doeblin argument
(Section~\ref{subsec:noise}). For each we give the constants entering Theorem~\ref{thm:main} and the way they are
obtained; Table~\ref{tab:inputs} collects them. The computations are scripts of the package \texttt{DiffusionExperiments.jl}, named in each subsection.

The two deterministic examples illustrate how the same variance
bound can be applied on an interval and on the circle, using
Legendre and Fourier approximations, respectively. In the random
examples, Gaussian noise provides the regularity needed to treat
maps with critical points. For the logistic map, the certified
enclosures establish that the asymptotic variance depends
non-monotonically on the noise amplitude.

\subsection{Lanford's map}\label{subsec:lanford}

Let $T(x) = 2x + \tfrac12x(1 - x) \bmod 1$ on $[0,1]$ and $\varphi(x) = x^2$. The map has two full
increasing branches, and $T'(x) = 5/2 - x \in [3/2, 5/2]$. This is the example of~\cite{bahsoun2016}, where
$\sigma^2(\varphi) \in [0.3458, 0.4152]$ is proved~\cite[Theorem~1.1]{bahsoun2016};
\cite[Theorem~2]{jenkinson2018} gives
$0.36010948619916067 < \sigma^2(\varphi) < 0.36010948619916067 + 10^{-17}$, and
\cite[Theorem~2.5(b)]{wormell2019} an enclosure of radius $6\times10^{-124}$.

As a map of the circle $T$ is continuous with a jump of $T'$ at $0$, and $\varphi$ is not periodic, so
$\varphi \notin \mathcal A_\eta$ and the Fourier scheme of Appendix~\ref{app:schemes} does not apply. We conjugate
by $x = (t + 1)/2$ to $[-1,1]$ and work in the Legendre scheme of Appendix~\ref{app:legendre}; the Birkhoff
sums, and hence $\sigma^2$, are unchanged, and the weak space $L^2([-1,1], \Leb)$ is $L^2([0,1], \Leb)$, $\Leb$ being the normalised Lebesgue measure on each. In
the new variable $\varphi$ is a polynomial of degree $2$, so $\Pi^{\mathrm L}_N\varphi = \varphi$ for $N \ge 2$:
$k_N = 0$, and $E_{\mathrm{III}} = 0$ since $\Pi^{\mathrm L}_N$ is orthogonal.

\emph{Spaces and (H1)(i).} The strong space is $E_{\rho,2}$ with the seminorm $V$ of
Lemma~\ref{lem:legendre-two-norms}, so $E_{s\to w} = (1 - \rho^{-2})^{-1/2}$, and (H1)(i) is
Remark~\ref{rem:legendre-case-i}, with $M$ the least integer for which $A_M < 1$. Assumption~\ref{ass:analytic}
holds for the conjugated map, whose two branches are increasing, with the geometry $(r, \rho, R)$ below,
checked by the function \texttt{certify\_compatibility} of RigorousInvariantMeasures.jl, \cite{RigorousInvariantMeasures.jl}, which encloses the
image under each branch of the boundary of $E_r$ and the minimum of $|T'|$ on it. The geometry is a free
choice; we take the one that gives the smallest bound on a grid of $r$ and $\rho$
(\texttt{docs/literate/example1\_scan.jl}).

\emph{(H3).} By the multiplication subsection of Appendix~\ref{app:legendre}, with
$\varphi = \tfrac38 + \tfrac12T_1 + \tfrac18T_2$,
$\|M_\varphi\|_\rho \le \tfrac38 + \tfrac12(\rho + \tfrac1{2\rho}) + \tfrac18(\rho^2 + \tfrac1{2\rho^2})$, and
$\|M_\varphi\|_s \le \|M_\varphi\|_\rho + 2$ by Lemma~\ref{lem:legendre-multiplication}; $\|\varphi\|_\infty = 1$.

\emph{Discretisation.} Here $P_w = 1$, $\Rbar = \max\{1, R_N\}$, $K_N$ is that of
Lemma~\ref{lem:legendre-two-norms}, $M_w \le W^{1/2}$, and $\delta_N$ is Corollary~\ref{cor:legendre-LY-L1}. The
matrix of $Q_N$ is computed by the function \texttt{galerkin\_matrix\_from\_chebyshev} of
RigorousInvariantMeasures.jl in interval arithmetic, as in Section~\ref{subsec:legendre-matrix}, with $N' = 2N$.

\emph{The resolvent and the density.} Proposition~\ref{prop:bridge}, and $\|h\|_s \le 1 + B/(1 - A)$ by
Lemma~\ref{lem:h-bound}.

\emph{Results.} We take $(r, \rho, R) = (4.25, 4.295, 4.743)$; \texttt{certify\_compatibility} gives
$W \le 2.2762$ and the images of $\partial E_r$ outside $E_{4.7439}$. Then $M = 49$, $A \le 0.9208$,
$B \le 1.33\times10^{33}$ and $\|h\|_s \le 1.68\times10^{34}$. Table~\ref{tab:lanford} gives, for $N = 64$ to
$512$ at this geometry, the inputs of Theorem~\ref{thm:main} that change with $N$ and the radius of the
enclosure; the matrix, the products in $\hat\sigma^2_N$ and the residuals are computed in $1280$-bit interval
arithmetic. At $N = 512$,
\[
\sigma^2(x^2) \in 0.36010948619916067289882418682857674924166\ldots \footnote{Here and below, ``$x \in 0.d_1\ldots d_k\ldots$ with radius $r$'' means that $x$ belongs to $[m-r,\, m+r]$, where $m = 0.d_1\ldots d_k\ldots$ is the value computed by the program, of which only the first $k$ digits are displayed.}
\]
with radius $3.0\times10^{-254}$, inside the interval of~\cite[Theorem~2]{jenkinson2018}. For
$\varphi(x) = \cos(2\pi x) = -\cos(\pi t)$ the Chebyshev coefficients are $-J_0(\pi)$ and $-2(-1)^mJ_{2m}(\pi)$ at degree
$2m$, with $|J_k(\pi)| \le (\pi/2)^k/k!$; $k_N$ is bounded by their tail, $\Pi^{\mathrm L}_N\varphi$ is computed
through the change of basis from Chebyshev to Legendre coefficients, $\|M_\varphi\|_\rho \le 591.32$, and
$E_{\mathrm{III}} = 0$. It gives
\[
\sigma^2(\cos 2\pi x) \in 0.70413231938324251721829397340140187859726\ldots
\]
with radius $3.6\times10^{-252}$ at $N = 512$. In every row the
bound is, to the digits shown, the term $E_{\mathrm P}$. The computation is
\texttt{docs/literate/example1.jl} of DiffusionExperiments.jl.

\begin{table}[ht]
\centering
\small
\renewcommand{\arraystretch}{1.2}
\begin{tabular}{@{}rrrrrrrr@{}}
\toprule
 & & & & & & \multicolumn{2}{c}{radius} \\
\cmidrule(l){7-8}
$N$ & $R_N$ & $\delta_N$ & $R_s$ & $\varepsilon_N$ & $d_N$ & $x^2$ & $\cos 2\pi x$ \\
\midrule
64  & 4.988 & $1.2\times10^{-41}$  & $8.7\times10^{34}$ & $2.1\times10^{-85}$  & $9.7\times10^{-7}$   & $5.9\times10^{29}$ & $7.0\times10^{31}$ \\
128 & 5.589 & $3.5\times10^{-82}$  & $9.7\times10^{34}$ & $8.7\times10^{-172}$ & $3.3\times10^{-47}$  & $2.3\times10^{-11}$ & $2.7\times10^{-9}$ \\
256 & 6.225 & $3.4\times10^{-163}$ & $1.1\times10^{35}$ & $1.1\times10^{-344}$ & $3.5\times10^{-128}$ & $2.7\times10^{-92}$ & $3.2\times10^{-90}$ \\
512 & 6.962 & $3.1\times10^{-325}$ & $1.3\times10^{35}$ & $1.9\times10^{-349}$ & $3.6\times10^{-290}$ & $3.0\times10^{-254}$ & $3.6\times10^{-252}$ \\
\bottomrule
\end{tabular}
\caption{Lanford's map, $\varphi(x) = x^2$ and $\cos 2\pi x$, Legendre scheme on $E_{\rho,2}$, case~(i), with
$(r, \rho, R) = (4.25, 4.295, 4.743)$: the inputs of Theorem~\ref{thm:main} that depend on $N$, and the radius
of the enclosure of $\sigma^2(\varphi)$. Every entry is an upper bound, rounded up.}
\label{tab:lanford}
\end{table}

\subsection{A perturbation of the doubling map}\label{subsec:doubling}

Let $T(x) = 2x + 0.1\sin(2\pi x) \bmod 1$ on $\mathbb{T}$ and $\varphi(x) = \cos(2\pi x)$. The map is an
analytic map of the circle of degree $2$, with $T'(x) = 2 + 0.2\pi\cos(2\pi x) \ge 2 - 0.2\pi$.
The observable is a trigonometric polynomial of degree $1$, so $\Pi_N\varphi = \varphi$ for $N \ge 1$ and
$k_N = 0$; $E_{\mathrm{III}} = 0$ since $\Pi_N$ is orthogonal.

\emph{Spaces and (H1)(i).} The strong space is $\mathcal A_\rho$ of Definition~\ref{def:A-eta}, the weak space
$L^2$, and (H1)(i) is Corollary~\ref{cor:strip-LY-L1}. Assumption~\ref{ass:strip} is checked for each
$\rho$ with $r = \rho - 10^{-4}$ by the function \texttt{certify\_compatibility} of RigorousInvariantMeasures.jl,
which encloses $\operatorname{Im}T$ on $1024$ arcs of each line $\operatorname{Im}y = \pm r$ and
$\operatorname{Re}T'$ on a cover of $[0,1]\times[-r,r]$ by $64\times64$ boxes: since $\operatorname{Re}T' > 0$ on the
strip and $\operatorname{Im}T = 0$ on the real line, $\operatorname{Im}T(y \pm ir)$ has the sign of $\pm1$, and its
modulus exceeds the computed lower bound, of which $\eta'$, written $R$ below, is taken $10^{-9}$ smaller. The
constants are $A = A_M$, $B = A_M + B'_M$; the strip half-width $\rho$, on the grid $\{0.01, 0.02, \dots, 0.27\}$,
and the split $M \le 400$ are free parameters of the bound, and for each $N$ we report the pair that gives the
smallest bound. Then $\|h\|_s \le 1 + B/(1 - A)$ by Lemma~\ref{lem:h-bound}, $R_s$ is
Proposition~\ref{prop:bridge} with $E_{s\to w} = 1$, and $\delta_N$ is Corollary~\ref{cor:strip-LY-L1}.

\emph{(H3).} Here $\|M_\varphi\|_s \le 1 + e^{2\pi\rho}$ and $\|\varphi\|_\infty = 1$.

\emph{Discretisation.} Here $P_w = 1$, $\Rbar = \max\{1, R_N\}$, $K_N = e^{-2\pi(N+1)\rho}$ by
Lemma~\ref{lem:KN-analytic}. For $M_w$: with $(\tau_j)$ the two inverse branches,
$|Lf|^2 \le (\sum_j\tau_j')(\sum_j|f\circ\tau_j|^2\tau_j')$ by Cauchy--Schwarz, so
$M_w^2 \le \sup_y\sum_j\tau_j'(y) \le 2/(2 - 0.2\pi)$, i.e.\ $M_w \le 1.2076$.

\emph{The matrix.} Since $e^{-2\pi ijT(y)} = e^{-4\pi ijy}e^{-i(\pi j/5)\sin 2\pi y}$ and
$e^{-iz\sin\theta} = \sum_nJ_n(z)e^{-in\theta}$, the entries of $Q_N$ are
\[
(Q_N)_{jk} = \int_0^1e^{2\pi iky}e^{-2\pi ijT(y)}\,dy = J_{k-2j}(\pi j/5),\qquad |j|, |k| \le N,
\]
which we enclose with the Bessel functions of Arb, \cite{johansson2017}; $Q_N$ is computed with no aliasing.

\emph{Results.} Table~\ref{tab:doubling}; the products and residuals are computed in $1280$-bit interval
arithmetic. At $N = 512$,
\[
\sigma^2(\cos 2\pi x) \in 0.2763895081575880394608461830324798956090\ldots
\]
with radius $4.0\times10^{-314}$. In every row the bound is, to the digits shown, the term $E_{\mathrm P}$. The
computation is \texttt{docs/literate/example2.jl} of DiffusionExperiments.jl.

\begin{table}[ht]
\centering
\footnotesize
\setlength{\tabcolsep}{4pt}
\renewcommand{\arraystretch}{1.2}
\begin{tabular}{@{}rrrrrrrrr@{}}
\toprule
$N$ & $\rho$ & $R$ & $M$ & $A$ & $B$ & $R_N$ & $R_s$ & radius \\
\midrule
64  & 0.21 & 0.24621 & 10 & 0.8041 & $1.5\times10^{6}$  & 4.449 & $3.4\times10^{7}$  & $6.2\times10^{-22}$ \\
128 & 0.23 & 0.25960 & 13 & 0.8715 & $3.8\times10^{8}$  & 5.026 & $1.5\times10^{10}$ & $2.6\times10^{-60}$ \\
256 & 0.24 & 0.26514 & 16 & 0.9335 & $7.8\times10^{10}$ & 5.660 & $6.6\times10^{12}$ & $2.4\times10^{-142}$ \\
512 & 0.25 & 0.26982 & 23 & 0.8587 & $1.3\times10^{16}$ & 6.359 & $5.6\times10^{17}$ & $4.0\times10^{-314}$ \\
\bottomrule
\end{tabular}
\caption{Perturbed doubling map, $\varphi(x) = \cos 2\pi x$, Fourier scheme on $\mathcal A_\rho$, case~(i): for each $N$,
the strip half-width $\rho$ and the split $M$ that give the smallest radius, the inputs of
Theorem~\ref{thm:main} that depend on them, and the radius of the enclosure of $\sigma^2$. $R$ is rounded down,
every other entry is an upper bound, rounded up.}
\label{tab:doubling}
\end{table}

\subsection{Lanford's map with additive Gaussian noise}\label{subsec:lanford-noise}

To compare with Section~\ref{subsec:lanford}, let $T$ be Lanford's map read on $\mathbb{T}$,
$X_{n+1} = T(X_n) + \omega_n \bmod 1$ with $\omega_n$ independent centred Gaussian of standard deviation
$\xi$, so $L = N_\xi\circ L_T$ with $\hat\rho_j = e^{-2\pi^2\xi^2j^2}$, and $\varphi(x) = \cos(2\pi x)$. We
take $\xi = 1/10$ and $\xi = 1/50$.

\emph{Spaces and (H1)(ii).} As in Section~\ref{subsec:noise}: $\Bs = \mathcal{A}_\eta$, $S_1 = S_2 = 1$,
$A = 0$, $B = V(\rho_\xi) = \sum_{j\ne0}e^{2\pi\eta|j| - 2\pi^2\xi^2j^2}$, $\|h\|_s \le 1 + B$.
The strip width $\eta$ is a free parameter of the bound: for each $N$ we report the $\eta$ on the grid
$\{0.01, 0.02, \dots\}$ that gives the smallest bound.
Changing $\eta$ changes the analytic norm used in the
certification, but not the stochastic system or its asymptotic
variance. A larger $\eta$ improves the Fourier projection
bound, while increasing the strong-norm constants.
The choice of $\eta$ balances these competing effects.
Each admissible choice gives a rigorous bound, so selecting
the smallest certified bound preserves the enclosure property.

\emph{(H2)} follows from the Doeblin argument of Section~\ref{subsec:noise}, which uses only the
positivity of the periodised kernel and $\|L_Tf\|_{L^1} \le \|f\|_{L^1}$.

\emph{(H3).} Here $\|M_\varphi\|_s \le 1 + e^{2\pi\eta}$ and $\|\varphi\|_\infty = 1$; $k_N = 0$ for $N \ge 1$,
and $E_{\mathrm{III}} = 0$.

\emph{Discretisation.} Here $P_w = 1$, $\Rbar = \max\{1, R_N\}$, $K_N = e^{-2\pi(N+1)\eta}$. By the
Cauchy--Schwarz argument of Section~\ref{subsec:doubling} and $\|N_\xi\|_{L^2\to L^2} \le 1$,
$M_w^2 \le \sum_j\sup|\tau_j'| = \sum_j1/\min|T_j'| $, which gives $M_w \le 1.0732$ by interval
evaluation of $T'$ on the two branches. Then $\|L\|_{\Bs\to\Bs} \le 1 + B$ by Remark~\ref{rem:LY}, and
$\delta_N \le K_N(1 + B + M_w)$ by Lemma~\ref{lem:deltaN}.

\emph{The matrix.} Since $T(x) = \tfrac52x - \tfrac12x^2$ on $[0,1]$ before reduction, the entries of
$Q_N$ are, for $|j|, |k| \le N$,
\[
(Q_N)_{jk} = \hat\rho_j\int_0^1e^{2\pi ikx}e^{-2\pi ijT(x)}\,dx
= \hat\rho_j\int_0^1e^{i\pi jx^2 + i\pi(2k - 5j)x}\,dx,
\]
a Fresnel integral: completing the square, with $\beta^2 = -i\pi j$ and $c = (2k - 5j)/(2j)$ for
$j \ne 0$, it is $\hat\rho_je^{-i\pi(2k - 5j)^2/(4j)}\tfrac{\sqrt\pi}{2\beta}\bigl(\operatorname{erf}(\beta(1 + c)) - \operatorname{erf}(\beta c)\bigr)$.
We enclose it with the complex error function of Arb, so $Q_N$ is computed with no aliasing; FFT
sampling of $L_Te_k$ would alias, and since $L_Te_k$ has a jump at $0$ on $\mathbb{T}$ the aliasing
error would not decay geometrically.

\emph{The resolvent.} Proposition~\ref{prop:bridge} with $A = 0$.

\begin{figure}[ht]
\centering
\includegraphics[width=0.62\textwidth]{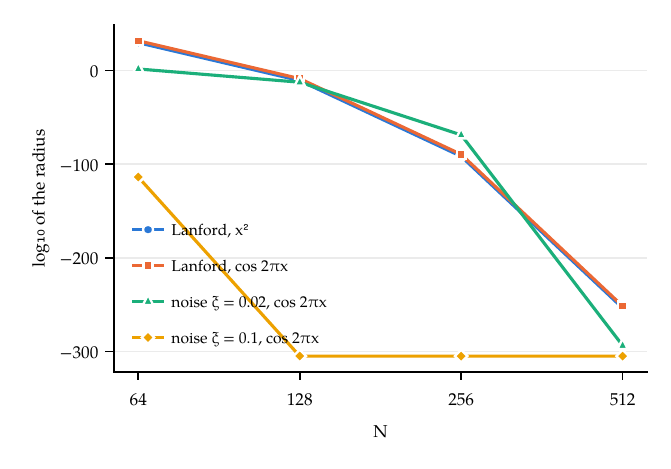}
\caption{The radius of the enclosure of $\sigma^2$ given by Theorem~\ref{thm:main}, against $N$: Lanford's
map with $\varphi = x^2$ and $\varphi = \cos 2\pi x$ in the Legendre scheme (Table~\ref{tab:lanford}), and with
additive Gaussian noise of standard deviation $\xi = 1/50$ and $\xi = 1/10$, $\varphi = \cos 2\pi x$, in the
Fourier scheme (Table~\ref{tab:lanford-noise}). Drawn by \texttt{docs/literate/figures.jl} of
DiffusionExperiments.jl from the records of examples 1 and 3.}
\label{fig:bound}
\end{figure}

\begin{figure}[ht]
\centering
\includegraphics[width=\textwidth]{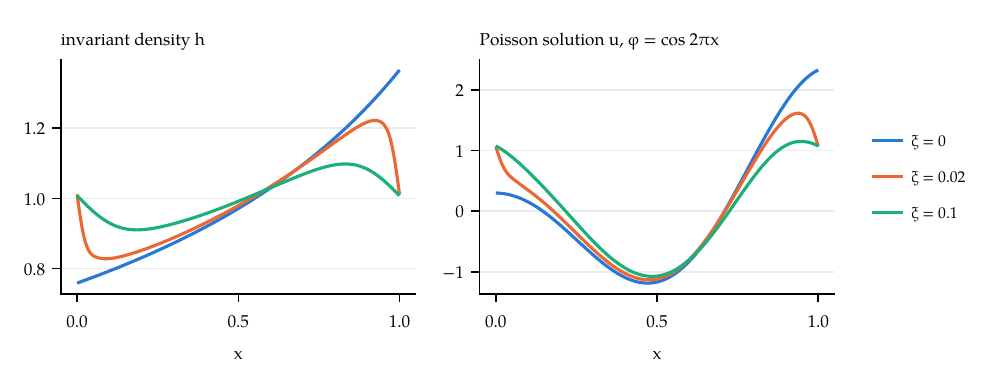}
\caption{The computed invariant density $h_N$ and the computed solution $\tilde u$ of the discrete Poisson
equation for $\varphi = \cos 2\pi x$, $N = 512$: Lanford's map ($\xi = 0$) in the Legendre scheme, and with
additive Gaussian noise of standard deviation $\xi = 1/50$ and $\xi = 1/10$ in the Fourier scheme. The
curves are drawn from the midpoints of the coefficients, by \texttt{docs/literate/figures.jl} of
DiffusionExperiments.jl.}
\label{fig:functions}
\end{figure}

\emph{Results.} Table~\ref{tab:lanford-noise}; the products and residuals are computed in
$1024$-bit interval arithmetic. For $\xi = 1/10$ the radius is $2.1\times10^{-114}$ at $N = 64$ and
$1.5\times10^{-305}$ for every $N \ge 128$; it no longer decreases there because $\varepsilon_N$ and
$\|\tilde r\|$, and hence $d_N$, are of the order of the working precision. For $\xi = 1/50$ the
Gaussian factor $e^{-2\pi^2\xi^2j^2}$ reaches $10^{-225}$ only at $j = 256$, and the radius decreases
from $5.3\times10^1$ at $N = 64$ to $2.7\times10^{-294}$ at $N = 512$. At $N = 512$ this gives
\begin{align*}
\sigma^2_{\xi = 1/10}(\cos 2\pi x) &\in 0.57303778773426090975420897788309045633\ldots
  &&\text{with radius } 1.5\times10^{-305},\\
\sigma^2_{\xi = 1/50}(\cos 2\pi x) &\in 0.62532838641515462921959801985090143896\ldots
  &&\text{with radius } 2.7\times10^{-294}.
\end{align*}
The computation is \texttt{docs/literate/example3.jl} of DiffusionExperiments.jl.
Figure~\ref{fig:bound} shows the radius of the enclosure against $N$ for Lanford's map with and
without noise, and Figure~\ref{fig:functions} the computed $h_N$ and $\tilde u$ at $N = 512$.

\begin{table}[ht]
\centering
\footnotesize
\setlength{\tabcolsep}{4pt}
\renewcommand{\arraystretch}{1.2}
\begin{tabular}{@{}rrrrrrrr@{}}
\toprule
$N$ & $\eta$ & $B$ & $R_N$ & $\delta_N$ & $R_s$ & $d_N$ & radius \\
\midrule
\multicolumn{8}{@{}l}{$\xi = 1/50$}\\
64 & 0.05 & $9.1\times10^{2}$ & 3.3179 & $1.3\times10^{-6}$ & $3.1\times10^{3}$ & $3.7\times10^{-3}$ & $5.3\times10^{1}$ \\
128 & 0.11 & $1.5\times10^{8}$ & 3.3179 & $2.9\times10^{-31}$ & $5.0\times10^{8}$ & $1.4\times10^{-22}$ & $3.9\times10^{-13}$ \\
256 & 0.21 & $3.5\times10^{25}$ & 3.3179 & $1.9\times10^{-122}$ & $1.2\times10^{26}$ & $2.2\times10^{-96}$ & $2.1\times10^{-69}$ \\
512 & 0.43 & $9.5\times10^{101}$ & 3.3179 & $1.2\times10^{-500}$ & $3.2\times10^{102}$ & $1.3\times10^{-305}$ & $2.7\times10^{-294}$ \\
\midrule
\multicolumn{8}{@{}l}{$\xi = 1/10$}\\
64 & 1.34 & $7.9\times10^{39}$ & 1.7597 & $1.7\times10^{-198}$ & $1.4\times10^{40}$ & $2.3\times10^{-158}$ & $2.1\times10^{-114}$ \\
128 & 2.69 & $1.1\times10^{158}$ & 1.7597 & $1.4\times10^{-789}$ & $1.9\times10^{158}$ & $2.3\times10^{-306}$ & $1.5\times10^{-305}$ \\
256 & 0.98 & $5.8\times10^{21}$ & 1.7597 & $3.2\times10^{-666}$ & $1.1\times10^{22}$ & $2.3\times10^{-306}$ & $1.5\times10^{-305}$ \\
512 & 0.46 & $3.2\times10^{5}$ & 1.7597 & $3.7\times10^{-639}$ & $5.6\times10^{5}$ & $2.4\times10^{-306}$ & $1.5\times10^{-305}$ \\
\bottomrule
\end{tabular}
\caption{Lanford's map with additive Gaussian noise of standard deviation $\xi$, observable
$\cos 2\pi x$, Fourier scheme on $\mathcal{A}_\eta$: for each $N$, the strip width $\eta$ that gives
the smallest radius, the inputs of Theorem~\ref{thm:main} that depend on it, and the radius of the
enclosure of $\sigma^2$. For $\xi = 1/10$ and $N \ge 128$ the radius is the same for a range of
$\eta$, and the one listed is the first found on the grid. Every entry is an upper bound, rounded up.}
\label{tab:lanford-noise}
\end{table}

\subsection{A unimodal map with additive Gaussian noise}\label{subsec:noise}

On $[-1,1]$ let $T_{\alpha,\beta}(x) := \beta - (1 + \beta)|x|^\alpha$, and consider
\[
X_{n+1} = \tau\bigl(T_{\alpha,\beta}(X_n) + \omega_n\bigr),
\]
with $\tau$ the reduction modulo $2$ to $[-1,1)$ and $\omega_n$ independent centred Gaussian of
standard deviation $\xi$; this is the family of~\cite{galatolo2025}. We take $\alpha = 3.5$, $\beta = 1$ and
$\xi = 1/10$. The observable is $\varphi(x) = \cos(\pi x)$; the observable $x^2$, as a function on
$\mathbb{R}/2\mathbb{Z}$, is continuous with a jump of its derivative at $\pm1$, so it is not in
$\mathcal{A}_\eta$ and (H3) fails there.

By $y = (x + 1)/2$, $\mathbb{R}/2\mathbb{Z}$ becomes $\mathbb{T}$, the noise has standard deviation
$\xi/2$, and the Fourier coefficients of the periodised kernel are
$\hat\rho_j = e^{-\pi^2\xi^2j^2/2}$; $L = N_\xi\circ L_T$ as in Example~\ref{ex:annealed}, and in
the new variable $\varphi(y) = -\cos(2\pi y)$, so $k_N = 0$ for $N \ge 1$ and $E_{\mathrm{III}} = 0$.

\emph{Spaces.} We take $\Bs = \mathcal{A}_\eta$ with $V$ and $\|\cdot\|_s$ of Definition~\ref{def:A-eta};
$S_1 = S_2 = 1$. The strip width $\eta$ is a free parameter of the bound; for each $N$ we report the
$\eta$ in $\{0.01, 0.02, \dots, 15\}$ that gives the smallest bound.

\emph{(H1)(ii)} holds with
\[
B = V(\rho_\xi) = \sum_{j\ne0}e^{2\pi\eta|j| - \pi^2\xi^2j^2/2}
\]
(Appendix~\ref{app:schemes}); it uses only $\|L_Tf\|_{L^1} \le \|f\|_{L^1}$, not expansion, and
$T_{\alpha,\beta}$ has a critical point at $0$. By Lemma~\ref{lem:h-bound} with $A = 0$,
$\|h\|_s \le 1 + B$; $\|L\|_{\Bs\to\Bs} \le 1 + B$.

\emph{(H2).} Let $c := \min_{\mathbb{T}}\rho_\xi > 0$, the minimum of the periodised kernel in the
variable $y$. For a density $f$, $Lf(y) = \int\rho_\xi(y - T(z))f(z)\,dz \ge c$. If $g \in \Vz$ and
$\|g\|_{L^1} = 1$, write $g = f_1 - f_2$ with $f_1, f_2 \ge 0$ of mass $\tfrac12$ each; then
$Lf_i - c/2 \ge 0$ has mass $(1 - c)/2$, and
$\|Lg\|_{L^1} \le \|Lf_1 - c/2\|_{L^1} + \|Lf_2 - c/2\|_{L^1} = 1 - c$. So
$\|L^n|_{\Vz}\|_{L^1\to L^1} \le (1 - c)^n$; this is the Doeblin argument of~\cite{galatolo2025},
where Lebesgue measure on $[-1,1]$ has mass $2$ and the rate reads $1 - 2c$, with $c$ the minimum of
the density with respect to that measure. By~(H1)(ii) and $\|Lg\|_{L^1} \le \|g\|_{L^1}$,
$\|Lg\|_s \le (1 + B)\|g\|_{L^1}$; with $\|f\|_{L^1} \le \|f\|_s$, for
$f \in \Vz\cap\mathcal{A}_\eta$
\[
\|L^{n+1}f\|_s \le (1 + B)\,\|L^nf\|_{L^1} \le (1 + B)(1 - c)^n\|f\|_s,
\]
so the spectral radius of $L$ on $\Vz\cap\mathcal{A}_\eta$ is at most $1 - c$. Applied to
$L\one - \one \in \Vz$, the same bound makes $(L^n\one)$ a Cauchy sequence in $\mathcal{A}_\eta$;
its limit $h$ satisfies $Lh = h$ and $\ell(h) = 1$. Since
$\mathcal{A}_\eta = \operatorname{span}\{h\} \oplus (\Vz\cap\mathcal{A}_\eta)$, through
$f = \ell(f)h + (f - \ell(f)h)$, and both summands are invariant, (H2) holds with $\theta = 1 - c$.
Nothing is used of $T$ beyond $\|L_Tf\|_{L^1} \le \|f\|_{L^1}$ and positivity.
We remark that a positive kernel is not a hypothesis of Theorem~\ref{thm:main} or of
Proposition~\ref{prop:bridge}: it is used here only to verify~(H2) for this example, and for a kernel
that vanishes somewhere, e.g.\ one with compact support, (H2) has to be obtained in another way.

\emph{(H3).} By Appendix~\ref{app:schemes}, $\|M_\varphi\|_s \le \|\varphi\|_\infty + \|\varphi\|_{\mathcal{A}_\eta} = 1 + e^{2\pi\eta}$.

\emph{Discretisation.} Here $P_w = 1$, $\Rbar = \max\{1, R_N\}$, $K_N = e^{-2\pi(N + 1)\eta}$ by
Lemma~\ref{lem:KN-analytic}. The operator $L_T$ is not bounded on $L^2$, because of the critical point, but
$\|N_\xi g\|_{L^2} = \|\hat\rho\,\hat g\|_{\ell^2} \le \|\rho_\xi\|_{L^2}\|g\|_{L^1}$, so
$M_w \le \|\rho_\xi\|_{L^2} = (\sum_je^{-\pi^2\xi^2j^2})^{1/2}$.
Numerically, $M_w \le 2.3753$. The matrix is computed as in Section~\ref{subsec:computed-matrix},
from $N' = 1024N$ or $N' = 8192N$ samples, with the aliasing of row $j$ bounded by
Lemma~\ref{lem:alias-kink} and multiplied by $\hat\rho_j$, and with $\xi$ entered as an interval
enclosing $1/10$.

Here $N$ determines the dimension of the approximation space,
whereas $N'$ controls the sampling used to assemble the matrix.
Increasing $N'$ at fixed $N$ reduces the certified aliasing
error without enlarging the approximation space.
The two choices of $N'$ therefore help distinguish the error
due to matrix assembly from that due to finite-dimensional
approximation.

\emph{The resolvent.} Proposition~\ref{prop:bridge} with $A = 0$, with
$\delta_N \le K_N(1 + B + M_w)$.

\emph{Results.} In the variable $y$, $\varphi = -\cos 2\pi y$, and $\sigma^2(-\varphi) = \sigma^2(\varphi)$.
Table~\ref{tab:unimodal} gives the bound of Theorem~\ref{thm:main}. The midpoints of $\hat\sigma^2_N$
for $N = 64$ and $N = 128$ agree to within $6\times10^{-17}$, and at $N = 128$, $N' = 8192N$,
\[
\sigma^2(\cos\pi x) \in 0.0772611006627036 + [-7.63, 7.63]\times10^{-8}.
\]
For $N \ge 64$ the bound falls by a factor of $64$ between $N' = 1024N$ and $N' = 8192N$, as do
$\varepsilon_N$ and the perturbation of the matrix in the bound for $R_N$. The computation is the
script \texttt{docs/literate/example4.jl} of DiffusionExperiments.jl; the matrix is computed by the
function \texttt{deterministic\_discretized} of PlateauExperiment.jl, \cite{PlateauExperiment.jl}.

\begin{table}[ht]
\centering
\small
\renewcommand{\arraystretch}{1.2}
\begin{tabular}{@{}rrrrrr@{}}
\toprule
 & & \multicolumn{2}{c}{$N' = 1024N$} & \multicolumn{2}{c}{$N' = 8192N$} \\
\cmidrule(lr){3-4}\cmidrule(l){5-6}
$N$ & $\eta$ & $\varepsilon_N$ & bound & $\varepsilon_N$ & bound \\
\midrule
32  & 0.17 & $4.43\times10^{-6}$ & $2.34\times10^{-3}$ & $6.90\times10^{-8}$ & $2.27\times10^{-3}$ \\
64  & 0.34 & $1.11\times10^{-6}$ & $1.96\times10^{-5}$ & $1.73\times10^{-8}$ & $3.06\times10^{-7}$ \\
128 & 0.34$^*$ & $2.77\times10^{-7}$ & $4.89\times10^{-6}$ & $4.32\times10^{-9}$ & $7.63\times10^{-8}$ \\
\bottomrule
\end{tabular}
\caption{The unimodal map $T_{3.5,1}$ with noise $\xi = 1/10$, $\varphi(x) = \cos\pi x$: $\varepsilon_N$
and the bound of Theorem~\ref{thm:main} for two numbers $N'$ of samples. In every row $R_N \le 2.20$;
for $\eta = 0.34$, $B \le 1.76\times10^{11}$ and $R_s \le 3.85\times10^{11}$. ${}^*$For $N = 128$ and $N' = 1024N$ the best $\eta$ is $0.33$. Every entry is an upper
bound, rounded up.}
\label{tab:unimodal}
\end{table}

\subsection{The logistic map with Gaussian noise}\label{subsec:logistic}

As a function of the noise, we take the logistic map $x \mapsto ax(1 - x)$, $a = 3.83$, the map
of~\cite{sato2018}, with additive Gaussian noise of standard deviation $\xi$ and the state space
reduced modulo~$1$, and $\varphi(x) = \cos 2\pi x$. In $y = 2x - 1$ the map is $T_{2,\beta}$ of
Section~\ref{subsec:noise} with $\beta = a/2 - 1 = 183/200$, and the noise has standard deviation
$2\xi$; the hypotheses and constants are those of Section~\ref{subsec:noise}, with $\alpha = 2$.
Since $T_{2,\beta}$ does not depend on $\xi$, the matrix of the deterministic operator, with the
aliasing bound of Lemma~\ref{lem:alias-kink}, is computed once, at $N = 512$ from $N' = 1024N$
samples, in $278$~s; for each $\xi$ and each $N \le 512$ its rows are multiplied by $\hat\rho_j$, and
Theorem~\ref{thm:main} is evaluated, in less than $8$~s, with $\alpha$, $\beta$ and $\xi$ entered as
intervals around their decimal values.

\begin{figure}[ht]
\centering
\includegraphics[width=\textwidth]{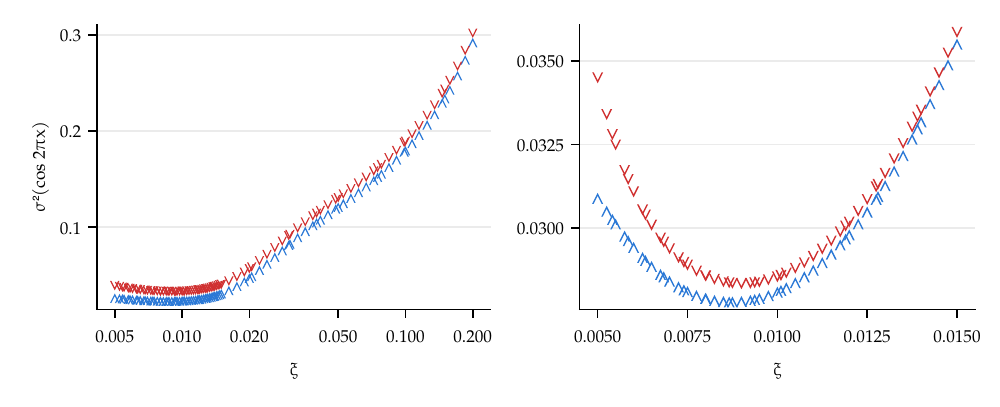}
\caption{The logistic map $x \mapsto 3.83x(1 - x)$ with Gaussian noise of standard deviation $\xi$,
$\varphi(x) = \cos 2\pi x$: for each $\xi$, the enclosure of $\sigma^2(\varphi)$ given by Theorem~\ref{thm:main} at the $N$
with the smallest bound, between the tips of a lower caret (blue) and an upper caret (red); left,
$0.005 \le \xi \le 0.2$ on a logarithmic axis, right, $0.005 \le \xi \le 0.015$. Drawn by
\texttt{docs/literate/figures.jl} of DiffusionExperiments.jl from the record of \texttt{docs/literate/example5.jl}.}
\label{fig:logistic-sigma}
\end{figure}

Table~\ref{tab:logistic} gives, for each $\xi$, the enclosure at the $N$ with
the smallest bound. The computed values decrease from $\xi = 0.2$ to
$\xi = 0.01$; the enclosures at $\xi = 0.005$ and $\xi = 0.015$ both lie above
the one at $\xi = 0.01$. Hence $\sigma^2(\varphi)$ is not monotone in $\xi$:
the lower endpoints of the enclosures at $\xi = 0.015$ and $\xi = 0.005$
($0.03567$ and $0.03105$) exceed the upper endpoint at $\xi = 0.01$
($0.02838$). For $\xi = 0.004$ and $\xi = 0.003$ no $\eta$ satisfies the
condition $D_N > 0$ of Proposition~\ref{prop:bridge} for $N \le 256$, and at
$N = 512$ the bounds are $1.06 \times 10^{-2}$ and $1.91 \times 10^{3}$,
respectively. Figure~\ref{fig:logistic-sigma} shows the enclosures at $93$ values of $\xi$ from
$0.005$ to $0.2$, the $12$ of Table~\ref{tab:logistic} in that range and $81$ more, of which $53$
lie in $[0.005, 0.015]$. The computation is \texttt{docs/literate/example5.jl} of
\texttt{DiffusionExperiments.jl}.

\begin{table}[ht]
\centering
\small
\renewcommand{\arraystretch}{1.15}
\begin{tabular}{@{}rrlrr@{}}
\toprule
$\xi$ & $N$ & $\hat\sigma^2_N$ & bound & $R_N$ \\
\midrule
0.2    & 128 & 0.29690535576 & $1.24\times10^{-9}$ & 1.26 \\
0.15   & 128 & 0.23861259988 & $2.98\times10^{-9}$ & 1.41 \\
0.1    & 128 & 0.18450450929 & $1.20\times10^{-8}$ & 1.73 \\
0.075  & 128 & 0.15681742713 & $3.36\times10^{-8}$ & 2.00 \\
0.05   & 128 & 0.12576380013 & $1.38\times10^{-7}$ & 2.32 \\
0.04   & 128 & 0.10962263303 & $2.92\times10^{-7}$ & 2.46 \\
0.03   & 128 & 0.08626602847 & $7.85\times10^{-7}$ & 2.64 \\
0.02   & 128 & 0.05189872768 & $3.47\times10^{-6}$ & 2.96 \\
0.015  & 256 & 0.03568193647 & $1.09\times10^{-5}$ & 3.37 \\
0.01   & 256 & 0.02831460158 & $6.34\times10^{-5}$ & 4.37 \\
0.0075 & 512 & 0.02849567977 & $2.33\times10^{-4}$ & 5.33 \\
0.005  & 512 & 0.03269580618 & $1.64\times10^{-3}$ & 7.26 \\
\bottomrule
\end{tabular}
\caption{The logistic map $3.83x(1 - x)$ with Gaussian noise of standard deviation $\xi$ modulo~$1$,
$\varphi(x) = \cos 2\pi x$: midpoint of $\hat\sigma^2_N$ and bound of Theorem~\ref{thm:main} at the $N$
in $\{128, 256, 512\}$ with the smallest bound. The bounds and $R_N$ are upper bounds, rounded up.}
\label{tab:logistic}
\end{table}

\subsection{Summary of the inputs}

Table~\ref{tab:inputs} collects, for the four systems, the inputs of
Theorem~\ref{thm:main} that are not computed in $\UN$: the functional
setting, the constants of the discretisation, and the bounds on the
infinite-dimensional operator. The logistic map of
Section~\ref{subsec:logistic} uses the column of the unimodal map, with
$\alpha = 2$ and $\beta = 183/200$. The remaining inputs ($R_N$, $\tilde r$,
$\varepsilon_N$, $\|h_N\|$, $\|h_N\|_\infty$, $\mu_N$, $\|\varphi_N\|$) are
computed in $\UN$ for each $N$, as listed in Remark~\ref{rem:inputs}.

In every example the bounds on $\|h\|_s$ and $\|M_\varphi\|_s$ are a priori: they follow from the
Lasota--Yorke constants and from the observable alone. Together with $R_s$ they determine the term
$\delta_N R_s \|\hat\varphi h\|_s$ of $E_P$, which is the bound, to the digits shown, for Lanford's map
and for the perturbed doubling map.

\begin{table}[ht]
\centering
\footnotesize
\renewcommand{\arraystretch}{1.25}
\begin{tabular}{@{}lllll@{}}
\toprule
 & Lanford & doubling & unimodal, noise & Lanford, noise \\
\midrule
(H1) & (i) & (i) & (ii) & (ii) \\
$\Bs$ & $E_{\rho,2}$ & $\mathcal{A}_\rho$ & $\mathcal{A}_\eta$ & $\mathcal{A}_\eta$ \\
$V$ & $\|f - \ell(f)\one\|_\rho$ & $\sum_{j\ne0}e^{2\pi\rho|j|}|\hat f_j|$ & $\sum_{j\ne0}e^{2\pi\eta|j|}|\hat f_j|$ & as left \\
$E_{s\to w}$ & $(1 - \rho^{-2})^{-1/2}$ & $1$ & $1$ & $1$ \\
$A$, $B$ & Remark~\ref{rem:legendre-case-i} & Corollary~\ref{cor:strip-LY-L1} & $0$, $V(\rho_\xi)$ & $0$, $V(\rho_\xi)$ \\
$K_N$ & Lemma~\ref{lem:legendre-two-norms} & $e^{-2\pi(N+1)\rho}$ & $e^{-2\pi(N+1)\eta}$ & $e^{-2\pi(N+1)\eta}$ \\
$P_w$ & $1$ & $1$ & $1$ & $1$ \\
$M_w$ & $W^{1/2}$ & $(2/(2 - 0.2\pi))^{1/2}$ & $\|\rho_\xi\|_{L^2}$ & $1.0732$ \\
$\delta_N$ & Corollary~\ref{cor:legendre-LY-L1} & Corollary~\ref{cor:strip-LY-L1} & Lemma~\ref{lem:deltaN} & Lemma~\ref{lem:deltaN} \\
$\|h\|_s$ & $1 + B/(1 - A)$ & $1 + B/(1 - A)$ & $1 + B$ & $1 + B$ \\
$\|M_\varphi\|_s$ & Lemma~\ref{lem:legendre-multiplication} & $1 + e^{2\pi\rho}$ & $1 + e^{2\pi\eta}$ & $1 + e^{2\pi\eta}$ \\
$R_s$ & Proposition~\ref{prop:bridge} & Proposition~\ref{prop:bridge} & Proposition~\ref{prop:bridge} & Proposition~\ref{prop:bridge} \\
$k_N$, $E_{\mathrm{III}}$ & $0$ for $x^2$ ($N \ge 2$) & $0$ ($N \ge 1$) & $0$ ($N \ge 1$) & $0$ ($N \ge 1$) \\
\bottomrule
\end{tabular}
\caption{The inputs of Theorem~\ref{thm:main} that do not come from the computation in $\UN$.
The rest ($R_N$, $\tilde r$, $\varepsilon_N$, $\|h_N\|$, $\|h_N\|_\infty$, $\mu_N$, $\|\varphi_N\|$)
are listed in Remark~\ref{rem:inputs}.}
\label{tab:inputs}
\end{table}

\FloatBarrier
\section{Empirical estimates}\label{sec:empirical}

The asymptotic variance can also be estimated from a long orbit, with no bound on the error. We
describe the estimator we use and compare it with the certified enclosures of
Section~\ref{sec:examples}; the comparison tests the estimator, and the floating-point orbits it
is computed from, against a value known to many more digits than any statistical error.

\subsection{Batch means}

Let $x_0, \dots, x_{SM-1}$ be an orbit of length $SM$, split into $S$ segments of length $M$, and
let $\bar\varphi^{(s)} := M^{-1}\sum_{k=0}^{M-1}\varphi(x_{sM+k})$ be the mean of segment $s$. We set
\[
I^{(s)} := M\bigl(\bar\varphi^{(s)} - \mu_N\bigr)^2,\qquad
\hat\sigma^2_{S,M} := \frac1S\sum_{s=0}^{S-1}I^{(s)},
\]
where $\mu_N$ is the certified mean of Theorem~\ref{thm:main}, with $|\mu - \mu_N| \le c_N$. Centring
by $\mu_N$ instead of $\mu$ changes each $I^{(s)}$ by at most
$Mc_N\bigl(2|\bar\varphi^{(s)} - \mu| + c_N\bigr)$. We remark that centring by the empirical mean of
the segment itself gives $I^{(s)} = 0$; centring by the empirical mean of the whole orbit gives the
classical batch means estimator, with $S - 1$ degrees of freedom in place of $S$.

If $x_0$ is distributed according to $h\,\Leb$ and $C(k) := \int\varphi\,(\varphi\circ T^k)\,h\,d\Leb - \mu^2$,
centring at $\mu$ gives exactly
\[
\mathbb{E}\bigl[M(\bar\varphi^{(s)} - \mu)^2\bigr]
= \sigma^2 - \sum_{|k|\ge M}C(k) - \frac1M\sum_{|k|<M}|k|\,C(k),
\]
so the bias is of order $1/M$ when the correlations decay exponentially. If moreover the segments
are long enough to be treated as independent and the central limit theorem applies within each
of them, the $I^{(s)}/\sigma^2$ are approximately independent $\chi^2(1)$ variables, and
$S\hat\sigma^2_{S,M}/\sigma^2$ is approximately $\chi^2(S)$: the estimator has mean close to
$\sigma^2$ and standard deviation close to $\sigma^2(2/S)^{1/2}$. We compare it with a certified
value $\sigma^2_{\mathrm{cert}}$, whose radius is far below this standard deviation, through
\[
Z := \frac{\hat\sigma^2_{S,M} - \sigma^2_{\mathrm{cert}}}{\sigma^2_{\mathrm{cert}}(2/S)^{1/2}},
\]
which is approximately standard normal for large $S$ if the two approximations above hold.
Plotting $\hat\sigma^2_{S,M}$ against $M$ at fixed $SM$ shows where the bias in $1/M$ stops being
visible.

\subsection{Orbits}

For the systems with additive noise the orbit is a sample of the Markov chain of
Example~\ref{ex:annealed}, with the $\omega_n$ drawn from a pseudo-random number generator. For a
deterministic map, an orbit computed in floating point is an orbit of a map of a finite set into
itself, and is eventually periodic; computer experiments on the orbit structure of such
discretisations of Lanford's map are in~\cite{lanford1998}. The certified enclosures give a
reference against which the effects of finite $M$, finite $S$ and finite precision can be measured
together.

\subsection{Comparison}

Table~\ref{tab:empirical} compares the estimator with the certified values of
Sections~\ref{subsec:lanford} and~\ref{subsec:lanford-noise}. Each run uses $64$ independent orbits
of $1.56\times10^8$ iterates, after $10^4$ iterates of burn-in, for $SM \approx 10^{10}$ in all. For
the deterministic map the orbits are computed in Float64 and in $128$-bit arithmetic from the same
starting points; for the noisy map, in Float64. Besides $Z$, we report $Z_E$, the same statistic
with $\sigma^2_{\mathrm{cert}}$ replaced by the expected value $E_M$ of the estimator given by the
identity above. The correlations $C(k)$ entering $E_M$ are computed as
$C(k) = \ell\bigl(\varphi\,Q_N^k((\varphi - \mu_N)h_N)\bigr)$, in $256$-bit floating point, with $N = 64$
for Lanford's map and for $\xi = 1/10$, and $N = 128$ for $\xi = 1/50$; as a check,
$C(0) + 2\sum_{k\ge1}C(k)$ agrees with $\sigma^2_{\mathrm{cert}}$ to within $10^{-34}$ in all four
cases. These $C(k)$ are not enclosures.

\begin{table}[ht]
\centering
\small
\renewcommand{\arraystretch}{1.15}
\begin{tabular}{@{}lrrrrrr@{}}
\toprule
arithmetic & $M$ & $E_M$ & $\hat\sigma^2_{S,M}$ & $\sigma^2_{\mathrm{cert}}(2/S)^{1/2}$ & $Z$ & $Z_E$ \\
\midrule
\multicolumn{7}{@{}l}{Lanford's map, $\varphi(x) = x^2$, $\sigma^2_{\mathrm{cert}} = 0.3601094862\ldots$}\\
128-bit & $10^2$ & $0.353793$ & $0.353725$ & $5.1\times10^{-5}$ & $-125.27$ & $-1.33$ \\
        & $10^3$ & $0.359478$ & $0.359419$ & $1.6\times10^{-4}$ & $-4.29$ & $-0.37$ \\
        & $10^4$ & $0.360046$ & $0.359945$ & $5.1\times10^{-4}$ & $-0.32$ & $-0.20$ \\
Float64 & $10^2$ & $0.353793$ & $0.353772$ & $5.1\times10^{-5}$ & $-124.34$ & $-0.40$ \\
        & $10^3$ & $0.359478$ & $0.358067$ & $1.6\times10^{-4}$ & $-12.67$ & $-8.75$ \\
        & $10^4$ & $0.360046$ & $0.355404$ & $5.1\times10^{-4}$ & $-9.23$ & $-9.11$ \\
\midrule
\multicolumn{7}{@{}l}{Lanford's map, $\varphi(x) = \cos 2\pi x$, $\sigma^2_{\mathrm{cert}} = 0.7041323194\ldots$}\\
128-bit & $10^2$ & $0.700549$ & $0.700600$ & $1.0\times10^{-4}$ & $-35.45$ & $+0.51$ \\
        & $10^3$ & $0.703774$ & $0.703397$ & $3.2\times10^{-4}$ & $-2.33$ & $-1.20$ \\
        & $10^4$ & $0.704096$ & $0.703342$ & $1.0\times10^{-3}$ & $-0.79$ & $-0.76$ \\
Float64 & $10^2$ & $0.700549$ & $0.701705$ & $1.0\times10^{-4}$ & $-24.36$ & $+11.60$ \\
        & $10^3$ & $0.703774$ & $0.703565$ & $3.2\times10^{-4}$ & $-1.80$ & $-0.66$ \\
        & $10^4$ & $0.704096$ & $0.706512$ & $1.0\times10^{-3}$ & $+2.39$ & $+2.42$ \\
\midrule
\multicolumn{7}{@{}l}{Lanford's map with noise, $\xi = 1/10$, $\varphi(x) = \cos 2\pi x$, $\sigma^2_{\mathrm{cert}} = 0.5730377877\ldots$}\\
Float64 & $10^2$ & $0.572443$ & $0.572531$ & $8.1\times10^{-5}$ & $-6.25$ & $+1.09$ \\
        & $10^3$ & $0.572978$ & $0.572522$ & $2.6\times10^{-4}$ & $-2.01$ & $-1.78$ \\
        & $10^4$ & $0.573032$ & $0.571550$ & $8.1\times10^{-4}$ & $-1.83$ & $-1.83$ \\
\midrule
\multicolumn{7}{@{}l}{Lanford's map with noise, $\xi = 1/50$, $\varphi(x) = \cos 2\pi x$, $\sigma^2_{\mathrm{cert}} = 0.6253283864\ldots$}\\
Float64 & $10^2$ & $0.624388$ & $0.624331$ & $8.9\times10^{-5}$ & $-11.27$ & $-0.65$ \\
        & $10^3$ & $0.625234$ & $0.624752$ & $2.8\times10^{-4}$ & $-2.06$ & $-1.72$ \\
        & $10^4$ & $0.625319$ & $0.625764$ & $8.9\times10^{-4}$ & $+0.49$ & $+0.50$ \\
\bottomrule
\end{tabular}
\caption{Batch means estimates from $64$ orbits of $1.56\times10^8$ iterates each, against the
certified value ($Z$) and against the expected value $E_M$ computed from the correlations ($Z_E$).
The number of segments is $S = 9.984\times10^{7}$, $9.984\times10^{6}$ and $9.984\times10^{5}$ for $M = 10^2$, $10^3$, $10^4$. The estimates are \texttt{docs/literate/example6.jl} and $E_M$ is \texttt{docs/literate/example7.jl} of
DiffusionExperiments.jl.}
\label{tab:empirical}
\end{table}

The Float64 orbits of Lanford's map are eventually periodic. From the $64$ starting points of
Table~\ref{tab:empirical}, and from $64$ further ones, Brent's algorithm finds that every orbit enters
one of two cycles, of periods $56\,983\,132$ ($119$ orbits) and $65\,309\,905$ ($9$ orbits), after a
transient of between $2.5\times10^6$ and $1.33\times10^8$ iterates (\texttt{docs/literate/example8.jl}). Each orbit of
Table~\ref{tab:empirical} has $1.56\times10^8$ iterates. With $64$ orbits of $1.56\times10^7$ iterates,
for $SM \approx 10^9$, and four independent sets of starting points, the Float64 and the $128$-bit
estimates give $|Z_E| \le 2.39$ at every $M$ from $10^2$ to $10^6$.

\subsection{The distribution of the Birkhoff sums}

Figure~\ref{fig:histograms}, in the introduction, shows histograms of $(S_n - n\mu_N)/\sqrt n$ over $10^6$ independent
Float64 orbits, started at points distributed according to Lebesgue measure, against the density of
$\mathcal{N}(0, \sigma^2_{\mathrm{cert}})$. Table~\ref{tab:hist-variance} gives the sample variances;
with $10^6$ samples the relative standard deviation of a sample variance is about $1.4\times10^{-3}$.

\begin{table}[ht]
\centering
\small
\renewcommand{\arraystretch}{1.15}
\begin{tabular}{@{}rrrrr@{}}
\toprule
$n$ & Lanford, $x^2$ & doubling & unimodal, $\xi = 1/10$ & Lanford, $\xi = 1/10$ \\
\midrule
$10$     & $0.286509$ & $0.292105$ & $0.100571$ & $0.565169$ \\
$10^2$   & $0.352601$ & $0.278329$ & $0.079738$ & $0.574151$ \\
$10^3$   & $0.360031$ & $0.276189$ & $0.077332$ & $0.572680$ \\
$10^4$   & $0.360669$ & $0.275911$ & $0.077381$ & $0.572355$ \\
$10^5$   & $0.360349$ & $0.275938$ & $0.077307$ & $0.574068$ \\
\midrule
$\sigma^2_{\mathrm{cert}}$ & $0.360109$ & $0.276390$ & $0.077261$ & $0.573038$ \\
\bottomrule
\end{tabular}
\caption{Sample variance of $(S_n - n\mu_N)/\sqrt n$ over $10^6$ orbits, against the certified
$\sigma^2$ rounded to six digits. The computation is \texttt{docs/literate/example9.jl} of
DiffusionExperiments.jl.}
\label{tab:hist-variance}
\end{table}

\section*{Acknowledgements}
The authors thank Y.~Sato for introducing them to noise-induced phenomena.
S.G.\  acknowledges the MIUR Excellence Department Project awarded to the
Department of Mathematics, University of Pisa, CUP I57G22000700001.

Claude (Anthropic) was used as an assistant for prose editing and code development.

\appendix
\section{The analytic schemes}\label{app:analytic}

Both schemes of the examples are built on spaces of analytic functions, on a strip for the Fourier
basis (Appendix~\ref{app:schemes}) and on a Bernstein ellipse for the Legendre basis
(Appendix~\ref{app:legendre}). In both the Lasota--Yorke inequality of case~(i) of~(H1) and the bound on
$\delta_N$ follow from the same three inputs: a gain of domain of $L$, a bound on the tail of the projection
from the larger domain, and a bound on the basis functions. We prove the two consequences once.

Let $(e_j)_{j\in J}$ be an orthonormal system in $L^2 = L^2(X, \Leb)$ of bounded functions with $e_0 = \one$,
let $J_0 \subset J_1 \subset \cdots$ be finite subsets of $J$ containing $0$, and let $\Pi_M$ be the orthogonal
projection of $L^2$ onto the span of $\{e_j : j \in J_M\}$. Let $\Bs$ carry a norm $N$ with $N(\one) = 1$ and
$e_j \in \Bs$ for every $j$, and set
\[
V(f) := N\bigl(f - \ell(f)\one\bigr),\qquad \|f\|_s := \|f\|_{L^1} + V(f) .
\]
Since $|\ell(f)| \le \|f\|_{L^1}$, $N(f) \le V(f) + \|f\|_{L^1}$. Let $Y \subset L^2$ be a normed space of
functions on $X$.

\begin{proposition}\label{prop:analytic}
Assume that there are constants $C$, $\tau_M$, $\tau^{\mathrm w}_M$, $\beta_j$ and $\nu_j$ such that
\begin{enumerate}[label=(\Alph*), nosep]
\item[(D)] for $f \in \Bs$, $Lf \in Y$ and $\|Lf\|_Y \le C\,N(f)$;
\item[(T)] for $g \in Y$, $(I - \Pi_M)g \in \Bs$ with $N((I - \Pi_M)g) \le \tau_M\|g\|_Y$, and
$\|(I - \Pi_M)g\| \le \tau^{\mathrm w}_M\|g\|_Y$;
\item[(B)] $\|e_j\|_\infty \le \beta_j$ and $N(e_j) \le \nu_j$ for $j \in J$.
\end{enumerate}
Then for every $M$ and $f \in \Bs$
\[
V(Lf) \le A_MV(f) + (A_M + B'_M)\|f\|_{L^1},\qquad A_M := C\tau_M,\quad
B'_M := \sum_{j\in J_M\setminus\{0\}}\beta_j\nu_j .
\]
If moreover (P1) holds with $K_N$ for $\Pi_N$ and $M_w \ge \|L\|_{L^2\to L^2}$, then for $Q_N = \Pi_NL\Pi_N$
\[
\delta_N = \|L - Q_N\|_{\Bs\to\Bw} \le C\tau^{\mathrm w}_N + M_wK_N,
\]
and this bound may be used in place of Lemma~\ref{lem:deltaN}.
\end{proposition}

\begin{proof}
By the duality $\int(Lf)g\,d\Leb = \int f\,(g\circ T)\,d\Leb$ of Section~\ref{sec:setting}, with $g = \bar e_j$,
\[
\langle Lf, e_j\rangle = \int f\,(\bar e_j\circ T)\,d\Leb,\qquad\text{so}\qquad |\langle Lf, e_j\rangle| \le \beta_j\|f\|_{L^1},
\]
since $T$ maps $X$ into itself and is nonsingular; for $j = 0$ this gives $\langle Lf, \one\rangle = \ell(f)$, and so
$\ell(Lf) = \ell(f)$. Hence
\[
Lf - \ell(Lf)\one = (I - \Pi_M)Lf + \sum_{j\in J_M\setminus\{0\}}\langle Lf, e_j\rangle e_j .
\]
By (D) and (T) the first term is in $\Bs$, with $N$ at most $\tau_M\|Lf\|_Y \le C\tau_MN(f)$; by (B) the
second has $N$ at most $\sum_{j\in J_M\setminus\{0\}}\beta_j\nu_j\|f\|_{L^1} = B'_M\|f\|_{L^1}$. So
$V(Lf) \le A_MN(f) + B'_M\|f\|_{L^1}$, and $N(f) \le V(f) + \|f\|_{L^1}$ gives the first inequality.

For the second we write $L - Q_N = (I - \Pi_N)L + \Pi_NL(I - \Pi_N)$. By (D) and (T),
$\|(I - \Pi_N)Lf\| \le \tau^{\mathrm w}_N\|Lf\|_Y \le C\tau^{\mathrm w}_NN(f)$. Since $\|\Pi_N\| = 1$, (P1) gives
$\|\Pi_NL(I - \Pi_N)f\| \le M_wK_NV(f)$. Finally $N(f) \le \|f\|_s$ and $V(f) \le \|f\|_s$.
\end{proof}

With the constants of the proposition, (H1)(i) holds with $A = A_M$ and $B = A_M + B'_M$ for any $M$ with
$A_M < 1$, and Lemma~\ref{lem:h-bound} and Proposition~\ref{prop:bridge} apply as stated, with
$\Rbar = \max\{1, R_N\}$ and $R_N$ the $L^2$ resolvent bound of the Galerkin matrix, since $\Pi_N$ is
orthogonal and $\one \in \operatorname{span}\{e_j : j \in J_N\}$, so that (P0) holds with $P_w = 1$. It remains, for
each scheme, to give $Y$ and the constants of (D), (T) and (B), and $K_N$.

\subsection{The Fourier scheme}\label{app:schemes}

On $\mathbb{T}$, $\hat f_j := \int f(x)e^{-2\pi ijx}\,dx$, $\UN := \operatorname{span}\{e^{2\pi ijx} : |j| \le N\}$
and $\Pi_N f := \sum_{|j|\le N}\hat f_je^{2\pi ijx}$. This is the setting of Appendix~\ref{app:analytic} with
$e_j(x) = e^{2\pi ijx}$, $J = \mathbb Z$ and $J_M = \{|j| \le M\}$; $E_{\mathrm{III}} = 0$ in Theorem~\ref{thm:main}.

\begin{definition}\label{def:A-eta}
For $\eta > 0$, $\mathcal{A}_\eta$ is the space of $f \in L^2(\mathbb{T}, \Leb)$ with
$\|f\|_{\mathcal{A}_\eta} := \sum_je^{2\pi|j|\eta}|\hat f_j| < \infty$~\cite[Definition~3.1]{blumenthal2025}.
As $\Bs$ we take $\mathcal{A}_\eta$ with $N = \|\cdot\|_{\mathcal{A}_\eta}$, so that $V(f) = \sum_{j\ne0}e^{2\pi|j|\eta}|\hat f_j|$
and $\|f\|_s = \|f\|_{L^1} + V(f)$.
\end{definition}

Since $|\hat f_0| \le \|f\|_{L^1}$ and $\|f\|_{L^1} \le \|f\| \le \|f\|_\infty \le \|f\|_{\mathcal{A}_\eta}$,
\[
\|f\|_{\mathcal{A}_\eta} \le \|f\|_s \le 2\|f\|_{\mathcal{A}_\eta},\qquad
\|f\| \le |\hat f_0| + V(f) \le \|f\|_{L^1} + V(f),
\]
so Assumption~\ref{ass:spaces} holds with $S_1 = S_2 = 1$, $E_{s\to w} = 1$, and $V(\one) = 0$. Each
$f \in \mathcal A_\eta$ extends analytically to the strip $\mathbb S_\eta := \{y \in \mathbb C/\mathbb Z : |\operatorname{Im}y| < \eta\}$, with
$\sup_{\mathbb S_\eta}|f| \le \|f\|_{\mathcal A_\eta}$, since $|e^{2\pi ijy}| = e^{-2\pi j\operatorname{Im}y} \le e^{2\pi|j|\eta}$
there~\cite[Lemma~3.2(b)]{blumenthal2025}. The seminorm $V$ is translation
invariant and $V(\rho * g) \le V(\rho)\|g\|_{L^1}$, since $|\hat g_j| \le \|g\|_{L^1}$; with
$\|L_Tg\|_{L^1} \le \|g\|_{L^1}$ this gives~(H1)(ii) for $L = N_\xi\circ L_T$ with $B = V(\rho_\xi)$.
Since $e^{2\pi|j|\eta} \le e^{2\pi|j-k|\eta}e^{2\pi|k|\eta}$,
$\|\varphi f\|_{\mathcal{A}_\eta} \le \|\varphi\|_{\mathcal{A}_\eta}\|f\|_{\mathcal{A}_\eta}$, and so
$\|M_\varphi\|_{\Bs\to\Bs} \le \|\varphi\|_\infty + \|\varphi\|_{\mathcal{A}_\eta}$ for
$\varphi \in \mathcal{A}_\eta$; this gives~(H3).

\begin{lemma}\label{lem:KN-analytic}
For $\Bs = \mathcal{A}_\eta$, (P1) holds with $K_N = e^{-2\pi(N+1)\eta}$.
\end{lemma}

\begin{proof}
We have $\|f - \Pi_Nf\| = (\sum_{|j|>N}|\hat f_j|^2)^{1/2} \le \sum_{|j|>N}|\hat f_j| \le e^{-2\pi(N+1)\eta}V(f)$.
\end{proof}

\subsubsection{Domain gain on a strip}\label{subsec:strip-two-norms}

In this subsection $\Bs = \mathcal A_\eta$ of Definition~\ref{def:A-eta}, and $T$ is a map of the circle; $\mathbb S_t$ is the strip of
half-width $t$.

\begin{assumption}\label{ass:strip}
The map $T$ of $\mathbb T$, of degree $d \ge 1$, extends analytically to a neighbourhood of
$\overline{\mathbb S_r}$ for some $0 < r \le \eta$, and there is $\eta' > \eta$ with
\[
\operatorname{Im}T(y + ir) \ge \eta',\qquad \operatorname{Im}T(y - ir) \le -\eta',\qquad y \in \mathbb R .
\]
\end{assumption}

For $r = \eta$ this is~\cite[Assumption~3.6]{blumenthal2025} read in the variable $y$ with $z = e^{2\pi iy}$, the annuli
$U_{e^{2\pi\eta}}$ and $U_{e^{2\pi\rho}}$ there being the strips $\mathbb S_\eta$ and $\mathbb S_{\eta'}$, with the
orientation of the two boundary lines written out. We write $q := e^{-2\pi(\eta' - \eta)}$.

\begin{lemma}\label{lem:strip-coefficients}
Under Assumption~\ref{ass:strip}, for $f \in \mathcal A_\eta$ and $j \in \mathbb Z$,
$|\widehat{Lf}_j| \le e^{-2\pi\eta'|j|}\|f\|_{\mathcal A_\eta}$.
\end{lemma}

\begin{proof}
By the duality of Section~\ref{sec:setting} with $g(x) = e^{-2\pi ijx}$,
\[
\widehat{Lf}_j = \int_0^1f(y)F_j(y)\,dy,\qquad F_j(y) := e^{-2\pi ijT(y)} .
\]
For $j = 0$ the bound holds since $|F_0| = 1$ and $\|f\|_{L^1} \le \|f\|_{\mathcal A_\eta}$.

Let $j > 0$. Since $T$ has integer degree $d$, $T(y + 1) = T(y) + d$ for the lift, so $F_j(y + 1) = F_j(y)$; by
Assumption~\ref{ass:strip}, $F_j$ is analytic on a neighbourhood of $\overline{\mathbb S_r}$. The function $f$
is analytic on $\mathbb S_\eta$, and it is continuous on $\overline{\mathbb S_\eta}$, since for
$|\operatorname{Im}y| \le \eta$ the series $\sum_k\hat f_ke^{2\pi iky}$ is dominated by
$\sum_k|\hat f_k|e^{2\pi|k|\eta} = \|f\|_{\mathcal A_\eta}$ and so converges uniformly; for the same reason
$|f(y)| \le \|f\|_{\mathcal A_\eta}$ on $\overline{\mathbb S_\eta}$. Since $r \le \eta$, the product $fF_j$ is then
analytic on $\mathbb S_r$, continuous on $\overline{\mathbb S_r}$ and $1$-periodic. Cauchy's theorem on the
rectangle with vertices $0$, $1$, $1 - ir'$, $-ir'$, for $0 < r' < r$, gives
\[
\int_0^1f(y)F_j(y)\,dy = \int_0^1f(y - ir')F_j(y - ir')\,dy,
\]
the integrals over the two vertical sides cancelling by periodicity; letting $r' \to r$, by uniform continuity
on the closed rectangle, the same holds with $r$ in place of $r'$. On the line $\operatorname{Im}y = -r$,
\[
|F_j(y - ir)| = e^{2\pi j\operatorname{Im}T(y - ir)} \le e^{-2\pi\eta'j}
\]
by Assumption~\ref{ass:strip}, and $|f(y - ir)| \le \|f\|_{\mathcal A_\eta}$; so
$|\widehat{Lf}_j| \le e^{-2\pi\eta'j}\|f\|_{\mathcal A_\eta}$. For $j < 0$ the line is moved to $\operatorname{Im}y = r$
instead, where $|F_j(y + ir)| = e^{-2\pi|j|\operatorname{Im}T(y + ir)} \le e^{-2\pi\eta'|j|}$. This is the
estimate in the proof of~\cite[Lemma~3.7]{blumenthal2025}, written in the variable $y$ and with the two
norms kept apart.
\end{proof}

\begin{corollary}\label{cor:strip-LY-L1}\label{lem:strip-deltaN}
Under Assumption~\ref{ass:strip}, for every $M \ge 0$ and $f \in \mathcal A_\eta$
\[
V(Lf) \le A_MV(f) + (A_M + B'_M)\|f\|_{L^1},\qquad
A_M := \frac{2q^{M+1}}{1 - q},\quad B'_M := 2\sum_{j=1}^Me^{2\pi\eta j},
\]
and, with $M_w \ge \|L\|_{L^2\to L^2}$,
\[
\delta_N \le \frac{2e^{-2\pi\eta'(N+1)}}{1 - e^{-2\pi\eta'}} + M_we^{-2\pi\eta(N+1)} .
\]
\end{corollary}

\begin{proof}
We apply Proposition~\ref{prop:analytic} with $\|g\|_Y := \sup_je^{2\pi\eta'|j|}|\hat g_j|$. By
Lemma~\ref{lem:strip-coefficients}, (D) holds with $C = 1$. For (T), since $e^{2\pi\eta|j|}e^{-2\pi\eta'|j|} = q^{|j|}$,
\[
N((I - \Pi_M)g) = \sum_{|j|>M}e^{2\pi\eta|j|}|\hat g_j| \le 2\sum_{j>M}q^j\,\|g\|_Y = \frac{2q^{M+1}}{1 - q}\|g\|_Y,
\]
and $\|(I - \Pi_M)g\| \le \sum_{|j|>M}|\hat g_j| \le 2\sum_{j>M}e^{-2\pi\eta'j}\|g\|_Y = \frac{2e^{-2\pi\eta'(M+1)}}{1 - e^{-2\pi\eta'}}\|g\|_Y$.
For (B), $\|e_j\|_\infty = 1$ and $N(e_j) = e^{2\pi\eta|j|}$, so $B'_M = 2\sum_{j=1}^Me^{2\pi\eta j}$. Finally (P1) holds with
$K_N = e^{-2\pi\eta(N+1)}$ by Lemma~\ref{lem:KN-analytic}.
\end{proof}

Since $q < 1$, $A_M < 1$ for $M$ large; $B'_M$ is of order $e^{2\pi\eta M}$.

\subsubsection{The computed matrix}\label{subsec:computed-matrix}

For a map $T$ of the circle, written as a lift with $T(y + 1) - T(y) \in \mathbb{Z}$, the entries of
$Q_N$ are
\[
(Q_N)_{jk} = \int_0^1 e^{2\pi iky}e^{-2\pi ijT(y)}\,dy = \hat f_j(-k),\qquad f_j := e^{-2\pi ijT},
\qquad |j|, |k| \le N,
\]
multiplied by $\hat\rho_j$ for the operator $N_\xi\circ L_T$. We compute the discrete coefficients
$\hat f_{j,N'}(k) := N'^{-1}\sum_{m=0}^{N'-1}f_j(m/N')e^{-2\pi ikm/N'}$ from $N' > N$ samples by the
interval FFT of RigorousInvariantMeasures.jl, which evaluates $T$ on enclosures of the sample points
and encloses the rounding of the transform, and enclose $\hat f_j(k)$, $|k| \le N$, through the aliasing identity
$\hat f_{j,N'}(k) = \sum_{q\in\mathbb{Z}}\hat f_j(k + qN')$ and the lemma below; there
$|k + qN'| \ge |q|N' - N$ for $|k| \le N$.

\begin{lemma}\label{lem:alias-kink}
Let $f_j' $ be absolutely continuous on $[0,1]$, with $f_j(0) = f_j(1)$, and
$C_j := (|f_j'(1) - f_j'(0)| + \|f_j''\|_{L^1})/(4\pi^2)$. Then $|\hat f_j(n)| \le C_j/n^2$ for $n \ne 0$,
and for $|k| \le N \le N'/4$, with $r := N/N'$,
\[
|\hat f_{j,N'}(k) - \hat f_j(k)| \le \frac{2C_j}{N'^2}\Bigl(\frac{1}{(1 - r)^2} + \frac{1}{1 - r}\Bigr).
\]
\end{lemma}

\begin{proof}
Two integrations by parts, the first with no boundary term since $f_j(0) = f_j(1)$, give the bound on
$\hat f_j(n)$. Then $\sum_{q\ne0}|\hat f_j(k + qN')| \le 2C_jN'^{-2}\sum_{q\ge1}(q - r)^{-2}$, and
$\sum_{q\ge2}(q - r)^{-2} \le \int_1^\infty(q - r)^{-2}\,dq = (1 - r)^{-1}$.
\end{proof}

For the unimodal map of Section~\ref{subsec:noise} in the variable $y \in [0,1]$, $\alpha > 1$,
$|T'(0)| = |T'(1)| = \alpha(1 + \beta)$, $\int_0^1|T''| = 2\alpha(1 + \beta)$ and
$\int_0^1T'^2 = \alpha^2(1 + \beta)^2/(2\alpha - 1)$, so Lemma~\ref{lem:alias-kink} holds with
\[
C_j = \frac{2|j|\alpha(1 + \beta)}{\pi} + \frac{j^2\alpha^2(1 + \beta)^2}{2\alpha - 1}.
\]

\subsection{The Legendre scheme}\label{app:legendre}

Let $X = [-1,1]$, let $T_k$ be the Chebyshev polynomials, and write $f = \sum_{k\ge0}c_kT_k$. For $r > 1$, $E_r$ is the open
region bounded by the Bernstein ellipse with foci $\pm1$ and semi-axis sum $r$; $|T_k| \le r^k$ on
$\overline{E_r}$. For $\rho > 1$,
\[
\|f\|_{\rho} := \Bigl(\sum_{k\ge0}|c_k|^2\rho^{2k}\Bigr)^{1/2},\qquad
E_{\rho,2} := \{f : \|f\|_\rho < \infty\}.
\]
$E_{\rho,2}$ is a Hilbert space, and its elements are analytic in $E_\rho$. This is the weighted
$\ell^2$ counterpart of the weighted $\ell^1$ spaces of~\cite[Section~3]{blumenthal2025}, which are
on annuli for the Fourier basis; the Taylor-coefficient version on discs is the space $H^2(D_r)$
of~\cite[Section~4]{nisoli2026}.

\subsubsection{Domain gain}

\begin{lemma}\label{lem:ellipse}
\begin{enumerate}[label=(\alph*), nosep]
\item Let $1 \le r < \rho$ and $f \in E_{\rho,2}$, and write $E_1 := [-1,1]$. Then
\[
\sup_{E_r}|f| \le \sum_k|c_k|r^k \le (1 - (r/\rho)^2)^{-1/2}\|f\|_\rho .
\]
\item Let $g$ be analytic and bounded by $M$ on $E_R$. Then $|c_0(g)| \le M$, $|c_k(g)| \le 2MR^{-k}$
for $k \ge 1$, and $\|g\|_R \le 2M$.
\end{enumerate}
\end{lemma}

\begin{proof}
We use the Joukowski map $x = J(z) := (z + z^{-1})/2$, which maps each circle $|z| = s > 1$ onto the Bernstein
ellipse of semi-axis sum $s$, the annulus $s^{-1} < |z| < s$ onto $E_s$, and the unit circle onto $[-1,1]$ twice,
with $T_k(J(z)) = (z^k + z^{-k})/2$.

(a) For $x \in \overline{E_r}$ write $x = J(z)$ with $1 \le |z| \le r$; then $|T_k(x)| \le (|z|^k + |z|^{-k})/2 \le r^k$,
and for $r = 1$ this is $|T_k| \le 1$ on $[-1,1]$.
By Cauchy--Schwarz,
\[
\sum_k|c_k|r^k \le \Bigl(\sum_k|c_k|^2\rho^{2k}\Bigr)^{1/2}\Bigl(\sum_k(r/\rho)^{2k}\Bigr)^{1/2}
= (1 - (r/\rho)^2)^{-1/2}\|f\|_\rho ,
\]
which is finite since $r < \rho$. So the series $\sum_kc_kT_k$ converges uniformly on $\overline{E_r}$, its sum
agrees with $f$ on $[-1,1]$, is analytic in $E_r$ for $r > 1$, and is bounded by $\sum_k|c_k|r^k$ there.

(b) Let $G(z) := g(J(z))$, analytic on $R^{-1} < |z| < R$ and bounded by $M$ there. On the unit circle
$G(e^{i\theta}) = g(\cos\theta) = c_0 + \sum_{k\ge1}c_k\cos k\theta$, and the Laurent coefficients of $G$ are its
Fourier coefficients on that circle, so $G(z) = c_0 + \sum_{k\ge1}\tfrac{c_k}{2}(z^k + z^{-k})$ on the annulus. For
$1 \le s < R$, Parseval on $|z| = s$ gives
\[
|c_0|^2 + \sum_{k\ge1}\frac{|c_k|^2}{4}\bigl(s^{2k} + s^{-2k}\bigr) = \frac1{2\pi}\int_0^{2\pi}|G(se^{i\theta})|^2\,d\theta \le M^2 .
\]
Hence $|c_0| \le M$ and $|c_k| \le 2Ms^{-k}$ for $k \ge 1$, and
$\sum_k|c_k|^2s^{2k} \le |c_0|^2 + 4(M^2 - |c_0|^2) \le 4M^2$. Letting $s \to R$, by monotone convergence,
gives $|c_k| \le 2MR^{-k}$ and $\|g\|_R \le 2M$.
\end{proof}

In $\ell^1$ the bound (a) holds with $r = \rho$ and constant $1$~\cite[Lemma~3.2(b)]{blumenthal2025};
in $\ell^2$ it needs $r < \rho$, and this is where the slightly larger ellipse on the input side
enters. On the output side (b) costs only a factor $2$, with no enlargement.

\begin{assumption}\label{ass:analytic}
There are $1 < r < R$ and $W$ such that for every $f$ analytic and bounded on $E_r$, $Lf$ is
analytic on $E_R$ and $\sup_{E_R}|Lf| \le W\sup_{E_r}|f|$.
\end{assumption}

For a map with finitely many full inverse branches $\tau_j$, $Lf = \sum_js_j\,f\circ\tau_j\,\tau'_j$
on $[-1,1]$, with $s_j = \pm1$ the constant sign of $\tau'_j$. Assumption~\ref{ass:analytic} holds
if each $\tau_j$ extends analytically to $E_R$ with $\tau_j(E_R) \subset E_r$, so that this
formula defines $Lf$ on $E_R$, and $W \ge \sup_{E_R}\sum_j|\tau'_j|$; compare
\cite[Assumption~3.6]{blumenthal2025}. Applied to $f = \one$, the assumption gives
$\sum_j|\tau_j'| = L\one \le W$ on $[-1,1]$, hence $\|Lg\|_\infty \le W\|g\|_\infty$ for bounded $g$ on
$[-1,1]$.

From now on $r < \rho < R$, and
\[
C_2 := \frac{2W}{(1 - (r/\rho)^2)^{1/2}} .
\]

\begin{lemma}\label{lem:domain-gain}
Under Assumption~\ref{ass:analytic}, $\|L\|_{E_{\rho,2}\to E_{R,2}} \le C_2$.
\end{lemma}

\begin{proof}
Let $f \in E_{\rho,2}$. By Lemma~\ref{lem:ellipse}(a), applied with $r < \rho$, $f$ extends analytically to $E_r$
with $\sup_{E_r}|f| \le (1 - (r/\rho)^2)^{-1/2}\|f\|_\rho$. By Assumption~\ref{ass:analytic}, $Lf$ is analytic on
$E_R$ with $\sup_{E_R}|Lf| \le W\sup_{E_r}|f|$. By Lemma~\ref{lem:ellipse}(b), applied to $g = Lf$ with
$M = W(1 - (r/\rho)^2)^{-1/2}\|f\|_\rho$, $\|Lf\|_R \le 2M = C_2\|f\|_\rho$.
\end{proof}

\subsubsection{Multiplication}

For (H3): from $T_kT_j = \tfrac12(T_{j+k} + T_{|j-k|})$, splitting $j < k$ and $j \ge k$, the
operator $M_{T_k}$ of multiplication by $T_k$ satisfies $\|M_{T_k}\|_\rho \le \rho^k + \tfrac12\rho^{-k}$,
so $\|M_\varphi\|_\rho \le |c_0(\varphi)| + \sum_{k\ge1}|c_k(\varphi)|(\rho^k + \tfrac12\rho^{-k})$.

\subsubsection{The Legendre projection}\label{subsec:legendre}

Throughout this subsection the weak space is $L^2 := L^2([-1,1], \Leb)$, $\Leb = \tfrac12dx$ the normalised Lebesgue measure, with norm $\|\cdot\|$,
$P_j$ are the Legendre polynomials, $\tilde P_j := (2j + 1)^{1/2}P_j$, which are orthonormal in $L^2$,
and $\Pi^{\mathrm L}_M$ is the orthogonal projection of $L^2$ onto the polynomials of degree at most
$M$. Since $\ell(P_j) = 0$ for $j \ge 1$, $\ell(\Pi^{\mathrm L}_Mf) = \ell(f)$; so (P0) holds,
$P_w = 1$ and $\|I - \Pi^{\mathrm L}_M\| = 1$. With $W$ as in Assumption~\ref{ass:analytic},
$\|Lf\| \le W^{1/2}\|f\|$, since $|Lf|^2 \le (\sum_j|\tau_j'|)(\sum_j|f\circ\tau_j|^2|\tau_j'|)$ and
$\sum_j|\tau_j'| \le W$ on $[-1,1]$.

\begin{lemma}\label{lem:legendre-cheb}
For $\rho \ge 1$ and $j \ge 0$, $\|P_j\|_\rho \le \rho^j$. Hence, for every polynomial $p$ of degree at
most $M$,
\[
\|p\|_\rho \le C_M\|p\|,\qquad C_M := \Bigl(\sum_{j=0}^M(2j + 1)\rho^{2j}\Bigr)^{1/2} .
\]
\end{lemma}

\begin{proof}
With $x = \cos\theta$, $1 - 2xt + t^2 = (1 - te^{i\theta})(1 - te^{-i\theta})$, and
$(1 - u)^{-1/2} = \sum_{l\ge0}\alpha_lu^l$ with $\alpha_l := \binom{2l}{l}4^{-l} > 0$. The generating
function $\sum_nP_n(x)t^n = (1 - 2xt + t^2)^{-1/2}$ then gives
$P_j(\cos\theta) = \sum_{l=0}^j\alpha_l\alpha_{j-l}\cos((j - 2l)\theta)$, so the Chebyshev coefficients
$a_{jk}$ of $P_j$ are nonnegative, vanish for $k > j$, and sum to $P_j(1) = 1$. Hence
$\|P_j\|_\rho = (\sum_ka_{jk}^2\rho^{2k})^{1/2} \le \rho^j\sum_ka_{jk} = \rho^j$. For
$p = \sum_{j\le M}b_j\tilde P_j$, $\|p\|^2 = \sum_j|b_j|^2$ and
$\|p\|_\rho \le \sum_j|b_j|(2j + 1)^{1/2}\rho^j \le C_M\|p\|$ by Cauchy--Schwarz.
\end{proof}

\begin{lemma}\label{lem:legendre-tail}
Let $1 \le \rho < R$ and $g \in E_{R,2}$. Then
\[
\|(I - \Pi^{\mathrm L}_M)g\|_\rho \le \tau_M\|g\|_R,\qquad
\tau_M := \Bigl(\sum_{k>M}\bigl(\rho^k + C_M\bigr)^2R^{-2k}\Bigr)^{1/2},
\]
and
\[
\|(I - \Pi^{\mathrm L}_M)g\| \le \frac{\rho^{-(M+1)}}{(1 - \rho^{-2})^{1/2}}\,\|g\|_\rho
\quad\text{for } \rho > 1,\ g \in E_{\rho,2} .
\]
In closed form, with $q = \rho/R$,
$\tau_M^2 = \frac{q^{2(M+1)}}{1 - q^2} + 2C_M\frac{(\rho/R^2)^{M+1}}{1 - \rho/R^2}
+ C_M^2\frac{R^{-2(M+1)}}{1 - R^{-2}}$.
\end{lemma}

\begin{proof}
Write $g = \sum_kc_kT_k$; the series converges in $L^2$, and $\Pi^{\mathrm L}_MT_k = T_k$ for $k \le M$,
so $(I - \Pi^{\mathrm L}_M)g = \sum_{k>M}c_k(T_k - \Pi^{\mathrm L}_MT_k)$. Here $\|T_k\|_\rho = \rho^k$
and, by Lemma~\ref{lem:legendre-cheb}, $\|\Pi^{\mathrm L}_MT_k\|_\rho \le C_M\|\Pi^{\mathrm L}_MT_k\| \le
C_M\|T_k\| \le C_M$, since $|T_k| \le 1$ on $[-1,1]$. So
$\|(I - \Pi^{\mathrm L}_M)g\|_\rho \le \sum_{k>M}|c_k|R^k\,(\rho^k + C_M)R^{-k} \le \tau_M\|g\|_R$ by
Cauchy--Schwarz. For the second bound, $\Pi^{\mathrm L}_Mg$ is the best approximation of $g$ in $L^2$
by polynomials of degree at most $M$, so
$\|(I - \Pi^{\mathrm L}_M)g\| \le \|g - \Pi_Mg\| \le \sup_{[-1,1]}|g - \Pi_Mg| \le \sum_{k>M}|c_k|$,
with $\Pi_M$ the Chebyshev truncation, and Cauchy--Schwarz against $\rho^{2k}$ gives the bound. The
closed form is the sum of three geometric series, convergent since $\rho < R$ and $R > 1$.
\end{proof}

\subsubsection{The analytic space with two norms}

This is the setting of Appendix~\ref{app:analytic} with $e_j = \tilde P_j$, $J = \{0, 1, \dots\}$,
$J_M = \{0, \dots, M\}$ and $N = \|\cdot\|_\rho$, which has $\|\one\|_\rho = 1$: for $\rho > 1$ and $f \in E_{\rho,2}$
\[
V(f) := \|f - \ell(f)\one\|_\rho,\qquad \|f\|_s := \|f\|_{L^1} + V(f),\qquad
E_{s\to w} := (1 - \rho^{-2})^{-1/2} .
\]

\begin{lemma}\label{lem:legendre-two-norms}
$V$ is a seminorm on $E_{\rho,2}$ with $V(\one) = 0$, and for $f \in E_{\rho,2}$
\[
\|f\|_\rho \le V(f) + \|f\|_{L^1},\qquad \|f\| \le E_{s\to w}V(f) + \|f\|_{L^1},\qquad
\|f\|_s \le (1 + 2E_{s\to w})\|f\|_\rho .
\]
Hence $\|\cdot\|_s$ is a norm equivalent to $\|\cdot\|_\rho$, $E_{\rho,2}$ is a Banach space for it, compactly
embedded in $L^2$, and Assumption~\ref{ass:spaces} holds with two norms, $S_1 = E_{s\to w}$ and
$S_2 = 1$, so that $\max\{S_1, S_2\} = E_{s\to w}$. Moreover $\|f - \Pi^{\mathrm L}_Nf\| \le K_NV(f)$ with
$K_N := \rho^{-(N+1)}E_{s\to w}$, which is (P1).
\end{lemma}

\begin{proof}
The map $f \mapsto f - \ell(f)\one$ is linear, so $V$ is a seminorm, and $V(\one) = 0$ since $\ell(\one) = 1$.
For $g \in E_{\rho,2}$, Lemma~\ref{lem:ellipse}(a) with $r = 1$ gives
$\|g\| \le \sup_{[-1,1]}|g| \le E_{s\to w}\|g\|_\rho$.
Since $\|\one\|_\rho = \|\one\| = 1$ and $|\ell(f)| \le \|f\|_{L^1}$, writing $f = (f - \ell(f)\one) + \ell(f)\one$
gives the first inequality, and, with the bound above applied to $g = f - \ell(f)\one$, the second. For the
third, $V(f) \le \|f\|_\rho + |\ell(f)| \le \|f\|_\rho + \|f\|_{L^1}$ and $\|f\|_{L^1} \le \|f\| \le E_{s\to w}\|f\|_\rho$.
The first and the third inequalities make $\|\cdot\|_s$ and $\|\cdot\|_\rho$ equivalent, and $E_{\rho,2}$ is a
Hilbert space for $\|\cdot\|_\rho$. The embedding in $L^2$ is compact, since the projections $\Pi^{\mathrm L}_K$ have finite
rank and $\|(I - \Pi^{\mathrm L}_K)f\| \le \rho^{-(K+1)}E_{s\to w}\|f\|_\rho$ by the second bound of Lemma~\ref{lem:legendre-tail}.
Finally $\Pi^{\mathrm L}_N\one = \one$, so $f - \Pi^{\mathrm L}_Nf = (I - \Pi^{\mathrm L}_N)(f - \ell(f)\one)$, and the second
bound of Lemma~\ref{lem:legendre-tail} applied to $g = f - \ell(f)\one$ gives (P1).
\end{proof}

\begin{corollary}\label{cor:legendre-LY-L1}\label{lem:legendre-deltaN}
Under Assumption~\ref{ass:analytic}, with $C_2$ and $R$ as there, for every $M \ge 0$ and $f \in E_{\rho,2}$
\[
V(Lf) \le A_MV(f) + (A_M + B'_M)\|f\|_{L^1},\qquad A_M := \tau_MC_2,\quad B'_M := \sum_{j=1}^M(2j + 1)\rho^j,
\]
and, for $Q_N = \Pi^{\mathrm L}_NL\Pi^{\mathrm L}_N$,
\[
\delta_N \le C_2\frac{R^{-(N+1)}}{(1 - R^{-2})^{1/2}} + W^{1/2}\frac{\rho^{-(N+1)}}{(1 - \rho^{-2})^{1/2}} .
\]
\end{corollary}

\begin{proof}
We apply Proposition~\ref{prop:analytic} with $Y = E_{R,2}$. By Lemma~\ref{lem:domain-gain}, (D) holds with
$C = C_2$. By Lemma~\ref{lem:legendre-tail}, (T) holds with $\tau_M$ as there and, from its second bound with $R$
in place of $\rho$, $\tau^{\mathrm w}_M = R^{-(M+1)}(1 - R^{-2})^{-1/2}$. For (B), the proof of
Lemma~\ref{lem:legendre-cheb} writes $P_j(\cos\theta)$ as a combination of the $\cos((j - 2l)\theta)$ with nonnegative
coefficients summing to $1$, so $|P_j| \le 1$ on $[-1,1]$ and $\|\tilde P_j\|_\infty \le (2j + 1)^{1/2}$, and the lemma
gives $\|\tilde P_j\|_\rho \le (2j + 1)^{1/2}\rho^j$; so $\beta_j\nu_j = (2j + 1)\rho^j$. Finally (P1) holds with
$K_N = \rho^{-(N+1)}(1 - \rho^{-2})^{-1/2}$ by Lemma~\ref{lem:legendre-two-norms}, and $M_w = W^{1/2}$.
\end{proof}

\begin{lemma}\label{lem:legendre-multiplication}
Let $\varphi \in L^\infty$ with $M_\varphi$ bounded on $E_{\rho,2}$. Then
$\|\varphi f\|_s \le (\|M_\varphi\|_\rho + 2\|\varphi\|_\infty)\|f\|_s$ for $f \in E_{\rho,2}$.
\end{lemma}

\begin{proof}
We have $\|\varphi f\|_{L^1} \le \|\varphi\|_\infty\|f\|_{L^1}$ and $|\ell(\varphi f)| \le \|\varphi\|_\infty\|f\|_{L^1}$, so, by
Lemma~\ref{lem:legendre-two-norms},
\[
V(\varphi f) \le \|\varphi f\|_\rho + |\ell(\varphi f)|
\le \|M_\varphi\|_\rho\bigl(V(f) + \|f\|_{L^1}\bigr) + \|\varphi\|_\infty\|f\|_{L^1} .
\]
Adding $\|\varphi f\|_{L^1}$, $\|\varphi f\|_s \le \|M_\varphi\|_\rho V(f) + (\|M_\varphi\|_\rho + 2\|\varphi\|_\infty)\|f\|_{L^1}$.
\end{proof}

\begin{remark}\label{rem:legendre-case-i}
For Lanford's map, Lemma~\ref{lem:legendre-two-norms} and Corollary~\ref{cor:legendre-LY-L1} place $E_{\rho,2}$
in case~(i) of~(H1), with $V$ as above, $A = A_M < 1$ and $B = A_M + B'_M$, and in Theorem~\ref{thm:main}
$\|\varphi h\|_s$ and $\|\hat\varphi h\|_s$ are bounded through Lemma~\ref{lem:legendre-multiplication}.
\end{remark}

\subsubsection{The computed matrix}\label{subsec:legendre-matrix}

The matrix of $Q_N = \Pi^{\mathrm L}_NL\Pi^{\mathrm L}_N$ on the orthonormal basis $e_k := \tilde P_k$ has entries
$\langle Le_k, e_j\rangle$, $0 \le j, k \le N$. We compute it from the interpolation of $Le_k$ at the $N' + 1$
Chebyshev points $\cos(i\pi/N')$, $N' \ge N$: if $Le_k = \sum_mc_mT_m$ and $p_{N'}(Le_k) = \sum_{m\le N'}a_mT_m$ is the
interpolant, then by the aliasing formula~\cite[Theorem~4.2]{trefethen2019}
$a_0 = c_0 + \sum_{l\ge1}c_{2lN'}$, $a_{N'} = c_{N'} + \sum_{l\ge1}c_{(2l+1)N'}$ and, for $0 < m < N'$,
$a_m = c_m + \sum_{l\ge1}(c_{2lN'+m} + c_{2lN'-m})$.

\begin{lemma}\label{lem:legendre-galerkin}
Under Assumption~\ref{ass:analytic}, let $M_k := W(2k + 1)^{1/2}r^k$. Then for $0 \le m \le N'$ and
$0 \le j, k \le N$
\[
|a_m - c_m| \le 2M_k\bigl(R^m + R^{-m}\bigr)\frac{R^{-2N'}}{1 - R^{-2N'}},\qquad
\Bigl|\langle Le_k, e_j\rangle - \sum_{m\le N'}c_m\langle T_m, e_j\rangle\Bigr| \le \frac{2M_kR^{-(N'+1)}}{1 - R^{-1}} .
\]
\end{lemma}

\begin{proof}
By the proof of Lemma~\ref{lem:legendre-cheb}, $P_k$ is a combination of $T_0, \dots, T_k$ with nonnegative
coefficients summing to $1$, and $|T_i| \le r^i \le r^k$ on $E_r$, so $\sup_{E_r}|e_k| \le (2k + 1)^{1/2}r^k$;
by Assumption~\ref{ass:analytic}, $Le_k$ is bounded by $M_k$ on $E_R$, and by Lemma~\ref{lem:ellipse}(b)
$|c_n| \le 2M_kR^{-n}$. Then
$\sum_{l\ge1}(|c_{2lN'+m}| + |c_{2lN'-m}|) \le 2M_k(R^{-m} + R^m)\sum_{l\ge1}R^{-2lN'}$, which also bounds the two
sums for $m = 0$ and $m = N'$. For the second bound, the coefficient of $e_j$ of
$\sum_{m>N'}c_mT_m$ is at most its $L^2$ norm, which is at most $\sup_{[-1,1]}|\sum_{m>N'}c_mT_m| \le \sum_{m>N'}|c_m|$.
\end{proof}

The coefficients $\langle T_m, e_j\rangle$ are rational multiples of $(2j + 1)^{1/2}$, from the change of basis
between Chebyshev and Legendre coefficients, which is computed exactly in rational arithmetic and
enclosed by outward rounding. The interpolation coefficients $a_m$ of $Le_k$ are enclosed by the
Chebyshev assembly of RigorousInvariantMeasures.jl, which evaluates $L$ on the interval enclosures of
the preimages of the Chebyshev points and encloses the rounding of the transform. So the matrix of
$Q_N$ is enclosed by $\sum_{m\le N'}\bigl(a_m + [-1, 1]\varepsilon_{m,k}\bigr)\langle T_m, e_j\rangle + [-1, 1]\varepsilon'_k$, with
$\varepsilon_{m,k}$ and $\varepsilon'_k$ the two bounds of Lemma~\ref{lem:legendre-galerkin}; this is
\texttt{galerkin\_matrix\_from\_chebyshev} of RigorousInvariantMeasures.jl, and we take $N' = 2N$.

\section{The resolvent at 1: Lasota--Yorke case}\label{app:bridge}

We follow the proof of~\cite[Proposition~A.7]{nisoli2026} at $z = 1$, restricted to $\Vz$, with the
Lasota--Yorke inequality in the form~(H1)(i), (ii) and the weak resolvent of the discretisation given
by Lemma~\ref{lem:resolvent-V0}.

\begin{proposition}\label{prop:bridge}
Assume (H1)(i) or (ii) and (P0)--(P2). If
\[
D_N := (1 - A)(1 - \Rbar\delta_N) - B\Rbar\delta_N > 0,
\]
then $I - L$ is invertible on $\Vz \cap \Bs$ and
\[
R_s \le \frac{1}{1 - A}\Bigl(\frac{(1 - A + B)\,\Rbar\bigl((1 - A)E_{s\to w} + \delta_N\bigr)}{D_N} + 1\Bigr).
\]
\end{proposition}

\begin{proof}
The space $\Vz\cap\Bs$ is closed and invariant under $L$, and the essential spectral radius of $L$ on it is
at most $A < 1$ (Section~\ref{sec:setting}), so $I - L$ is invertible there if it is injective.

Let $u \in \Vz\cap\Bs$, $f := (I - L)u$, $x := \|u\|$ and $y := V(u)$, so that $\|u\|_s \le x + y$, since $\|u\|_{L^1} \le \|u\|$.
Since $(I - Q_N)u = f + (L - Q_N)u$, with $f$ and $(L - Q_N)u$ in $\Vz$,
Lemma~\ref{lem:resolvent-V0} gives
\[
x \le \Rbar\bigl(\|f\| + \delta_N(x + y)\bigr).
\]
From $u = Lu + f$, (H1) and $\|u\|_{L^1} \le \|u\|$,
\[
y \le Ay + Bx + V(f),\qquad\text{i.e.}\qquad y \le \frac{Bx + V(f)}{1 - A}.
\]
Inserting the second inequality in the first,
\[
D_Nx \le \Rbar\bigl((1 - A)\|f\| + \delta_NV(f)\bigr) \le \Rbar\bigl((1 - A)E_{s\to w} + \delta_N\bigr)\|f\|_s ,
\]
using $\|f\| \le E_{s\to w}\|f\|_s$ and $V(f) \le \|f\|_s$, and then $\|u\|_s \le x + y \le \bigl((1 - A + B)x + V(f)\bigr)/(1 - A)$. With
$f = 0$ this gives $x = 0$, then $y = 0$, hence injectivity; in general it gives the bound.
\end{proof}

Only the inequality (H1) for $L$ is used; no Lasota--Yorke inequality is required of $Q_N$, so
no bound of $\Pi_N$ in $\Bs$ enters. In case~(ii), $A = 0$, the condition is
$\Rbar\delta_N(1 + B) < 1$, and $R_s \le (1 + B)\Rbar(E_{s\to w} + \delta_N)/D_N + 1$.

\begin{remark}
Proposition~\ref{prop:bridge} gives invertibility of $I - L$ on $\Vz\cap\Bs$, which is weaker
than~(H2): it excludes $1$, not the rest of the unit circle, from the spectrum of $L|_{\Vz}$.
Applied on a contour, the same argument certifies the spectral gap~\cite[Appendix~A]{nisoli2026};
we do not use this. (H2) is obtained in each example separately (Section~\ref{sec:examples}).
\end{remark}

\end{document}